\documentclass[11pt,a4paper]{article}
\usepackage[margin=25mm,top=26mm,bottom=29mm]{geometry}
\usepackage{graphicx,multirow}
\usepackage{amsmath,amssymb,amsfonts,amsthm,mathrsfs,mathtools}
\usepackage[title]{appendix}
\usepackage{xcolor,textcomp}
\usepackage{booktabs,adjustbox}
\usepackage{algorithm,algorithmic}
\usepackage{caption,subcaption}
\usepackage{enumitem}
\usepackage{url}
\usepackage[hidelinks]{hyperref}
\hypersetup{
  pdftitle={Fast Joint Graph Laplacian Learning with Nonconvex Sparsity Control},
  pdfauthor={Meixia Lin, Qian Zhang, Yangjing Zhang}
}
\DeclareUnicodeCharacter{2013}{\ifmmode\text{\textendash}\else\textendash\fi}
\SetEnumitemKey{dashlist}{label=\textendash,labelsep=0.5em,leftmargin=*,
    topsep=0.25em,itemsep=0.25em,parsep=0pt,partopsep=0pt}

\newcommand{\cA}{\mathcal{A}}

\newcommand{\Diag}[1]{\operatorname{Diag}(#1)}
\newcommand{\D}{\operatorname{D}}

\newcommand{\tr}{\operatorname{tr}}

\newcommand{\INITIALIZATION}{\item[\textbf{Initialization:}]}

\newtheorem{theorem}{Theorem}
\newtheorem{lemma}{Lemma}
\newtheorem{proposition}{Proposition}
\newtheorem{assumption}{Assumption}
\theoremstyle{remark}
\newtheorem{remark}{Remark}
\renewenvironment{proof}{\par\normalfont\trivlist
  \item[\hskip\labelsep\itshape Proof.]\ignorespaces}{\endtrivlist}
\newcommand{\keywords}[1]{\par\medskip\noindent\textbf{Keywords}\enspace
  {\def\and{\unskip\enspace$\cdot$\enspace}#1}\par}
\newcommand{\subclass}[1]{\par\medskip\noindent
  \textbf{Mathematics Subject Classification (2020)}\enspace
  {\def\and{\unskip\enspace$\cdot$\enspace}#1}\par}

\title{\bfseries Fast Joint Graph Laplacian Learning with\\Nonconvex Sparsity Control\thanks{Yangjing Zhang's research was supported by the National Key R\&D Program of China (No. 2023YFA1011100) and  the National Natural Science Foundation of China (No. 12571332).}}
\author{Meixia Lin\thanks{Institute of Statistics and Big Data, Renmin University of China, Beijing, China. E-mail: lin\_meixia@ruc.edu.cn} \and
Qian Zhang\thanks{Department of Applied Mathematics, The Hong Kong Polytechnic University, Hung Hom, Hong Kong. E-mail: qian-wm.zhang@polyu.edu.hk} \and
Yangjing Zhang\thanks{Yau Mathematical Sciences Center, Tsinghua University, Beijing, China. E-mail: yangjing\_zhang@tsinghua.edu.cn}}
\date{}

\begin{document}

\maketitle

\begin{abstract}
Graph Laplacian learning for high-dimensional matrix-variate data is fundamental for discovering complex dependency structures. To capture both row-wise and column-wise dependency structures, the Kronecker-sum (KS) model provides a natural and interpretable framework. While standard $\ell_1$ regularization is widely assumed to induce sparsity, we establish a counterintuitive theoretical result by proving that the $\ell_1$ penalty fails to promote sparsity in the KS-structured Laplacian model and, in fact, drives the solution toward dense factor graphs as the regularization parameter increases. Motivated by this limitation, we propose a KS-structured Laplacian model using nonconvex regularization to promote sparsity, and establish exact edge recovery guarantees under the MCP penalty. The primary computational bottleneck of this model lies in the highly nonlinear log-determinant of the KS term. To overcome this, we design an efficient inexact proximal DC algorithm, supported by an alternating direction method of multipliers with computable inexactness certificates and subsequential convergence guarantees to critical points. Extensive numerical experiments on synthetic and real-world datasets show that the proposed model generally outperforms existing $\ell_1$-based and Gaussian-based approaches in terms of sparsity recovery, estimation accuracy, and interpretability.
\keywords{Nonconvex penalty \and Graph Laplacian \and Difference of convex \and Kronecker-sum}
\subclass{90C26 \and 65K05 \and 90C90 \and 90C46}
\end{abstract}

\section{Introduction}
Matrix-variate data analysis has received increasing attention due to its wide range of applications, including spatiotemporal analysis \cite{genton2007separable}, genomics \cite{zhou2014gemini}, and recommendation systems \cite{allen2010transposable}. A fundamental problem in this domain is learning the underlying dependency structures among the entries of the matrix data, where graph Laplacian learning serves as a powerful characterization tool. In this context, a conventional approach is to vectorize the matrix-valued observations and infer dependencies via the sample covariance of the flattened data. Specifically, consider centered matrix-valued observations $\{Z^{(k)}\}_{k=1}^n \subseteq \mathbb{R}^{t \times s}$ (with $t, s \ge 2$). The corresponding sample covariance matrix is constructed by vectorizing each observation:
\begin{equation}\label{eq:def_S}
	S:=\frac{1}{n} \sum_{k=1}^n \operatorname{vec}(Z^{(k)})(\operatorname{vec}(Z^{(k)}))^\top \in\mathbb{S}^{ts}_+,
\end{equation}
where $\operatorname{vec}(\cdot)$ stacks the columns of a matrix into a vector. A widely adopted model is the sparse combinatorial graph Laplacian learning \cite{dong2016learning,egilmez2017graph,kalofolias2016learn,lake2010discovering}:
\begin{equation}\label{pr:G-lap}
	\begin{aligned}
		\min_{\Theta} \quad & -\log\det(\Theta + J_{ts}) + \langle \Theta, S \rangle + \lambda\|\Theta\|_{1,\operatorname{off}} \\[4pt]
		{\rm s.t.} \quad & \ \ \Theta \in \mathcal{L}^{ts} := \{\, \Theta \in \mathbb{S}_+^{ts} \mid \Theta {1}_{ts} = {0}_{ts},\ \Theta_{ij} \le 0 \text{ for } i \ne j \,\}.
	\end{aligned}
\end{equation}
Here, $\|\Theta\|_{1,\mathrm{off}} = \sum_{i \neq j} |\Theta_{ij}|$ is the off-diagonal $\ell_1$ penalty, ${1}_{ts}$ (resp. ${0}_{ts}$) denotes the all-ones (resp. all-zeros) vector in $\mathbb{R}^{ts}$, and $J_{ts} = {1}_{ts}{{1}_{ts}}^\top/{ts}$ is introduced to ensure the well-definedness of the log-determinant of connected Laplacians. Conceptually, model \eqref{pr:G-lap} extends Gaussian graphical models (GGMs) to intrinsic Gaussian Markov random fields (IGMRFs) \cite{egilmez2017graph} by employing the positive semidefinite Laplacian $\Theta$ as a generalized precision matrix. Within this framework, the off-diagonal $\ell_1$ penalty is imposed to enforce sparsity in the estimated graph; specifically, $\Theta_{ij}=0$ implies no edge connects the $i$-th and $j$-th variables in $\operatorname{vec}(Z)$.

A major limitation of model \eqref{pr:G-lap} is its treatment of matrix observations as unstructured vectors, which overlooks the inherent matrix geometry by modeling dependencies between individual entries without exploiting the shared dependency structures along the row and column dimensions. To incorporate this structural information, subsequent research has focused on decomposing dependencies into row-wise and column-wise components via two smaller matrices, $\Gamma\in\mathbb{S}^t$ and $\Omega\in\mathbb{S}^s$, which effectively reduce the dimensionality of the parameter space from $\mathcal{O}(t^2s^2)$ to $\mathcal{O}(t^2+s^2)$. A seminal work \cite{dawid1981some} introduced a Kronecker-product (KP) structure assumption for covariance matrices, under which the corresponding precision matrix takes the form $\Theta=\Omega\otimes\Gamma$.
Despite its extensive study \cite{allen2010transposable,tsiligkaridis2013convergence}, the KP structure tends to yield redundant dependencies and results in nonconvex formulations due to the bilinear coupling of $\Gamma$ and $\Omega$ \cite{kalaitzis2013bigraphical}. To address these issues, \cite{kalaitzis2013bigraphical} proposed a Kronecker-sum (KS) assumption on the precision matrix, defined as $\Theta=\Omega\oplus\Gamma = \Omega\otimes I_t + I_s \otimes \Gamma$. Beyond yielding substantially sparser dependency patterns, this formulation admits a natural interpretation: the graph structure of $\Theta$ arises as the Cartesian product of the row and column dependency graphs induced by $\Gamma$ and $\Omega$, respectively \cite[Section~1]{kalaitzis2013bigraphical}; see also \cite[Section~1.2, Table~1]{greenewald2019tensor}. For example, consider a matrix observation whose rows index time points and columns index spatial locations. While an unstructured precision matrix allows arbitrary dependencies between time-location pairs, both KP and KS capture temporal and spatial dependencies through $\Gamma$ and $\Omega$, respectively. KP additionally induces direct dependencies across both time and location, whereas KS restricts them to the same time or location, yielding a more parsimonious and interpretable conditional-dependence structure. Despite this sparsity, KS generally induces a nonseparable covariance structure, allowing covariances between different column pairs to change by different amounts across row pairs \cite[Section~1.2, Table~1]{greenewald2019tensor}. Moreover, KS admits a maximum-entropy characterization under prescribed row and column second moments \cite[Section~2.2]{kalaitzis2013bigraphical}. These structural and statistical properties have motivated extensive research on KS-structured precision matrix estimation
\cite{greenewald2019tensor,kalaitzis2013bigraphical,lin2024dnnlasso,yoon2022eiglasso}.
Building on this line of research, \cite{shi2024learning} incorporated the KS assumption into graph Laplacian estimation for matrix-variate data and proposed the following model:
\begin{align}
	\min_{\Gamma\in \mathcal{L}^t, \, \Omega\in \mathcal{L}^s} \
	-\log\det (\Omega \oplus\Gamma + J_{ts}) + \langle\Omega \oplus\Gamma, S\rangle + \lambda \|\Omega \oplus\Gamma\|_{1,{\rm off}},
	\label{eq:KSv2}
\end{align}
for which they established statistical consistency and developed a projected gradient (PG) algorithm (MWGL) to solve the resulting optimization problem.

Despite its appealing theoretical and empirical properties, the KS-structured Laplacian model \eqref{eq:KSv2} still faces two challenges concerning sparsity promotion and computational efficiency. First, the use of the $\ell_1$ penalty exhibits an intrinsic limitation of $\ell_1$-based Laplacian learning. As proved in \cite{ying2020nonconvex}, under Laplacian constraints, the $\ell_1$ regularizer is ineffective at promoting sparsity in model \eqref{pr:G-lap}.
This observation has motivated the development of several nonconvex alternatives, such as the minimax concave penalty (MCP) \cite{zhang2010nearly} and the smoothly clipped absolute deviation (SCAD) \cite{fan2001variable}, which have been demonstrated to induce sparsity more effectively and yield improved edge recovery \cite{ying2020nonconvex,zhang2023learning}. Although the KS-structured Laplacian model \eqref{eq:KSv2} empirically exhibits similar dense-solution behavior as observed in the standard Laplacian model \eqref{pr:G-lap}, extending such results to the KS setting is nontrivial due to the additional structural coupling induced by the KS formulation. In Theorem~\ref{thm:l1_sol}, we rigorously prove that the $\ell_1$-regularized KS model~\eqref{eq:KSv2} fails to promote sparsity, and for sufficiently large $\lambda$, all off-diagonal entries of both estimated factor Laplacians remain strictly negative. Second, existing solution methods face computational challenges in handling the coupled KS-structured log-determinant term. The objective in \eqref{eq:KSv2} involves the composition of a log-determinant term whose gradient is not globally Lipschitz and a KS operator that couples the matrix variables. This coupling may render standard PG methods inefficient. Although a recent work \cite{lin2024dnnlasso} exploited orthogonal invariance to facilitate KS-structured optimization, the presence of the centering matrix $J_{ts}$ breaks full orthogonal invariance, necessitating a more refined spectral analysis.

Building on these insights, we develop a  more effective sparsity-inducing formulation for KS-structured graph Laplacian learning, together with an efficient algorithm for solving the resulting optimization problem. Specifically, we propose the following KS-structured graph Laplacian model equipped with a difference-of-convex (DC) regularizer:
\begin{equation}
	\min_{\Gamma\in \mathcal{L}^t (A_t), \, \Omega\in \mathcal{L}^s (A_s)} \
	-{\log\det} (\Omega \oplus\Gamma + J_{ts}) + \langle\Omega \oplus\Gamma, S\rangle +  p(\Omega \oplus\Gamma),\label{eq:KS-nonconvex0}
\end{equation}
where the feasible sets $\mathcal{L}^t(A_t)$ and $\mathcal{L}^s(A_s)$ encode prior information on the row and column graph structures through the prescribed adjacency patterns $A_t\in \{0,1\}^{t \times t}$ and $A_s\in \{0,1\}^{s \times s}$. For a symmetric adjacency matrix \(A \in \{0,1\}^{d \times d}\), the set of Laplacians consistent with~\(A\) is defined by
\begin{equation*}
	\mathcal{L}^d(A)
	= \left\{
	\Theta \in \mathbb{S}^d_+ \,\middle|\,
	\Theta {1}_d = {0}_d,\
	\Theta_{ij} \le 0\ \text{if } A_{ij}=1,\
	\Theta_{ij} = 0\ \text{if } A_{ij}=0,\ \forall \ i\ne j
	\right\}.
\end{equation*}
This definition generalizes the standard Laplacian set \(\mathcal{L}^d\) in \eqref{pr:G-lap} by enforcing sparsity constraints according to~\(A\). In particular, choosing \(A={1}_d{{1}_d}^\top\) recovers $\mathcal{L}^d$. The sparsity-inducing DC regularizer $p:\mathbb{S}^{d}\to\mathbb{R}$ is defined as
\begin{align}
	p(\Theta)
	= \lambda \|\Theta\|_{1,\mathrm{off}}
	- h(\Theta),
	\qquad
	h(\Theta) = \sum_{i\neq j} h_{\lambda,\nu}(\Theta_{ij}),
	\label{eq: p_formula}
\end{align}
where \(\lambda>0\) and \(\nu>0\) are regularization parameters. The univariate function $h_{\lambda,\nu}:\mathbb{R}\to\mathbb{R}$ is convex, continuously differentiable, and even (i.e., $h_{\lambda,\nu}(x) = h_{\lambda,\nu}(-x)$), with $h_{\lambda,\nu}(0)=0$. And it satisfies the gradient bound $0 \le h'_{\lambda,\nu}(x) \le \lambda$ for all $x>0$. This formulation covers several popular nonconvex penalties, including MCP \cite{zhang2010nearly}, SCAD \cite{fan2001variable}, and a suitably scaled log-sum penalty \cite{candes2008enhancing}. As a representative example, we consider MCP, for which $h_{\lambda,\nu}$ in~\eqref{eq: p_formula} is given by
\begin{equation}\label{fct-MCP}
	h_{\lambda,\nu}(x)=
	\begin{cases}
		\dfrac{x^{2}}{2\nu},
		& |x|\le \nu\lambda,\\[4pt]
		\lambda|x| - \dfrac{1}{2}\nu\lambda^{2},
		& |x| > \nu\lambda,
	\end{cases}
	\qquad \lambda>0,\ \nu>1.
\end{equation}
In contrast to the $\ell_1$-regularized model \eqref{eq:KSv2}, our model \eqref{eq:KS-nonconvex0} with MCP achieves exact edge recovery and enjoys the oracle property under suitable conditions (see Theorem~\ref{thm:MCP_sparse_recovery}).

To solve problem \eqref{eq:KS-nonconvex0}, we develop an inexact proximal DC algorithm (ipDCA) and establish its convergence properties. Each ipDCA subproblem is solved via an alternating direction method of multipliers (ADMM), for which we provide implementable certificates to practically verify the subproblem inexactness conditions. A primary computational bottleneck in ADMM is that the KS-structured log-determinant term couples $\Gamma$ and $\Omega$. By exploiting the constant row sums of the proximal centers, we derive a spectral characterization of the joint proximal mapping, reducing its computation to a strongly convex optimization problem in only \(t+s\) eigenvalues. Extensive numerical experiments on both synthetic and real-world datasets demonstrate that the proposed model and algorithm generally outperform the existing alternatives in terms of graph structure recovery and numerical scalability.

Our work bridges two lines of research: nonconvex Laplacian learning \cite{ying2020nonconvex,zhang2023learning} and KS-structured graph estimation \cite{lin2024dnnlasso,shi2024learning}. While the former does not exploit the intrinsic dependency structure of matrix-valued observations, the latter employs $\ell_1$ regularization to promote sparsity in KS-structured graphical models without \cite{lin2024dnnlasso} or with \cite{shi2024learning} Laplacian constraints. Our theoretical analysis extends the findings of \cite{ying2020nonconvex} on the limitations of $\ell_1$ regularization from conventional Laplacian learning to KS-structured Laplacian learning, providing a principled motivation for our nonconvex model. Algorithmically, we extend the ipDCA framework of \cite{zhang2023learning} to the KS setting and generalize the spectral techniques of \cite{lin2024dnnlasso,shi2024learning} to account for the presence of the centering matrix \(J_{ts}\), leading to a tailored ADMM solver for the coupled subproblems. Table~\ref{tab:related_work} highlights the key distinctions between our work and existing approaches.

\vspace{-0.4cm}
\begin{table}[H]
    \centering
    \caption{Comparison with related works.}
    \label{tab:related_work}
    \small
    \setlength{\tabcolsep}{5pt}
    \vspace{-0.2cm}
    \begin{tabular}{lccccc}
        \toprule
        Method
        & \shortstack{KS\\structure}
        & \shortstack{Laplacian\\constraints}
        & Regularization
        & \shortstack{$\ell_1$-regularization\\failure analysis}
        & Algorithm \\
        \midrule
        \cite{ying2020nonconvex}
        & -- & \checkmark & Nonconvex
        & Single graph & DCA \\
        \cite{zhang2023learning}
        & -- & \checkmark & Nonconvex
        & -- & ipDCA \\
        \cite{lin2024dnnlasso}
        & \checkmark & -- & $\ell_1$
        & -- & ADMM \\
        \cite{shi2024learning}
        & \checkmark & \checkmark & $\ell_1$
        & -- & PG \\
        \midrule
        \textbf{This work}
        & \checkmark & \checkmark
        & \textbf{Nonconvex}
        & \textbf{KS factor graphs}
        & \textbf{ipDCA} \\
        \bottomrule
    \end{tabular}
\end{table}
\vspace{-0.3cm}

The remainder of the paper is organized as follows. We begin by examining the limitation of $\ell_1$-regularized KS-structured Laplacian learning model \eqref{eq:KSv2} and establishing sparsity recovery guarantees for its MCP-regularized counterpart in Section~\ref{sec: compare_l1_mcp}. To facilitate algorithmic development, we then introduce an edge-based parametrization for the proposed nonconvex model \eqref{eq:KS-nonconvex0}.
Building on this, an inexact proximal DC algorithm is developed in Section~\ref{sec:dc}. The resulting subproblems are addressed using ADMM with computable inexactness certificates in Section~\ref{sec:admm}. Numerical results on both synthetic and real datasets are presented in Section~\ref{sec:numerical}, followed by concluding remarks in Section~\ref{sec:conclusion}.

\smallskip
\noindent \textbf{Notations.}
The set $\mathbb{R}^d_{+}$ (resp. $\mathbb{R}^d_{++}$) denotes the nonnegative (resp. strictly positive) orthant of $\mathbb{R}^d$. The set $\mathbb{S}^d_{+}$ (resp. $\mathbb{S}^d_{++}$) denotes the set of $d \times d$ symmetric positive semidefinite (resp. positive definite) matrices. ${1}_d$ and ${0}_d$ denote all-ones and all-zeros vectors in $\mathbb{R}^d$, respectively. $I_d$ and ${0}_{d \times d}$ denote the identity and zero matrices, respectively. For a matrix $V \in \mathbb{R}^{d \times r}$, $\mathrm{span}(V)$ denotes the column space of $V$, and  $\mathrm{span}(V)^\perp$ denotes its orthogonal complement. We define $J_d := \frac{1}{d}{1}_d {1}_d^\top$, which is the orthogonal projection onto $\operatorname{span}({1}_d)$. For a matrix $X$, $X_{:,j}$ denotes its $j$-th column. 
The Euclidean norm is denoted by $\|\cdot\|$: for a vector $x$, $\|x\| = (\sum_i x_i^2)^{1/2}$; for a matrix $X$, $\|X\| = (\sum_{i,j} X_{ij}^2)^{1/2}$; and for a stacked variable $Z = (Z_1, \ldots, Z_q)$, where each $Z_i$ is a vector or a matrix, we define $\|Z\| = (\sum_{i=1}^q \|Z_i\|^2)^{1/2}$. We use $\|\cdot\|_2$ to denote the spectral (operator) norm of a matrix or a linear operator. For a vector $x$, $\operatorname{Diag}(x)$ denotes the diagonal matrix with diagonal entries given by $x$; for a square matrix $X$, $\operatorname{diag}(X)$ denotes the vector formed by diagonal entries of $X$. The notation $\delta_{+}(\cdot)$ denotes the indicator function of the nonnegative orthant, and $\Pi_{+}(\cdot)$ denotes the Euclidean projection onto the nonnegative orthant; in both cases, the underlying dimension is determined by the context.
For a finite set $\mathcal{E}$, $|\mathcal{E}|$ denotes its cardinality.

\section{From $\ell_1$ to nonconvex regularization}
\label{sec: compare_l1_mcp}
In this section, we examine the limitation of $\ell_1$ regularization in KS-structured Laplacian learning. Specifically, we show in Theorem~\ref{thm:l1_sol} that the $\ell_1$ penalty does not reliably induce sparsity in model \eqref{eq:KSv2}, forcing the solution toward dense factor graphs as the regularization strength increases. This observation motivates the use of nonconvex regularization in \eqref{eq:KS-nonconvex0}, which offers greater flexibility in promoting sparsity while reducing the shrinkage bias of large edge weights, with exact edge recovery guarantees established for MCP in Theorem~\ref{thm:MCP_sparse_recovery}. 
In addition, we introduce a reparameterization of the  model \eqref{eq:KS-nonconvex0} that lays the foundation for the efficient computational strategy developed in subsequent sections.

\subsection{Absence of sparsity in $\ell_1$ regularization}
In standard sparse estimation (e.g., Lasso), increasing the $\ell_1$ penalty parameter typically leads to sparser solutions. However, this behavior breaks down when Laplacian constraints are imposed. Although this lack of sparsity has been established theoretically for Laplacian constrained Gaussian graphical models \cite[Theorem~3.1]{ying2020nonconvex}, extending the corresponding analysis to the KS-structured setting is nontrivial due to the complex coupling between the row and column components induced by the KS structure. Despite this complexity, we prove in  Theorem~\ref{thm:l1_sol} that sufficiently large $\ell_1$ penalties in the KS Laplacian model \eqref{eq:KSv2}  still drive the solution toward dense factor Laplacians. Our proof departs substantially from existing analyses in \cite{ying2020nonconvex} by exploiting the specific spectral properties of the KS formulation.

To formalize this, we leverage two key structural decompositions. First, for any Laplacian matrix $\Theta \in \mathcal{L}^d$, the  $\ell_1$ penalty admits a linear representation: $ \|\Theta\|_{1,{\rm off}} = -  \sum_{i\neq j}\Theta_{ij} =   \operatorname{tr}(\Theta)$, where $\operatorname{tr}(\cdot)$ denotes the trace. Thus, for any $\Gamma\in \mathcal{L}^t$, $\Omega\in \mathcal{L}^s$, we have that 
$$
\|\Omega\oplus\Gamma\|_{1,{\rm off}} = \|\Omega\otimes I_t + I_s \otimes \Gamma\|_{1,{\rm off}} =  s\| \Gamma\|_{1,{\rm off}} +t\|\Omega\|_{1,{\rm off}} =s\operatorname{tr}(\Gamma) + t\operatorname{tr}(\Omega) .
$$
Second, the KS structure allows the inner product $\langle \Omega \oplus \Gamma, S \rangle$ to be decomposed into row-wise and column-wise components. Specifically, we define the row and column sample covariance matrices as
\begin{equation}\label{eq:covariance_matrices}
	R=\frac{1}{n} \sum_{k=1}^n Z^{(k)}(Z^{(k)})^\top \in\mathbb{S}^{t}_+ \quad \mbox{and} \quad W=\frac{1}{n} \sum_{k=1}^n (Z^{(k)})^\top Z^{(k)} \in\mathbb{S}^{s}_+.
\end{equation}
By \eqref{eq:def_S} and the vectorization and trace identities, we can simplify the inner product as $\langle\Omega\oplus\Gamma,S\rangle = \big\langle\Omega\otimes I_t+I_s\otimes\Gamma,\frac{1}{n}\sum_{k=1}^n\operatorname{vec}(Z^{(k)})(\operatorname{vec}(Z^{(k)}))^\top\big\rangle = \frac{1}{n}\sum_{k=1}^n  [\operatorname{tr}(\Gamma Z^{(k)}(Z^{(k)})^\top) + \operatorname{tr}(\Omega(Z^{(k)})^\top Z^{(k)}) ] = \langle\Gamma,R\rangle+\langle\Omega,W\rangle$.
Substituting these into problem~\eqref{eq:KSv2}, we obtain  the following equivalent formulation:
\begin{align}\label{pr:KS-L1}
	\min_{\Gamma\in \mathcal{L}^t, \, \Omega\in \mathcal{L}^s} \
	-\log\det(\Omega \oplus \Gamma + J_{ts}) + \langle \Gamma, R+s\lambda I_t \rangle + \langle \Omega, W + t\lambda I_s \rangle.
\end{align}
This reformulation reveals that the regularization parameter $\lambda$ acts solely as a diagonal shift to the covariance matrices $R$ and $W$, rather than a sparsity-inducing penalty.
We are now ready to analyze the solution behavior for large parameter $\lambda$. As formalized in Theorem~\ref{thm:l1_sol}, increasing $\lambda$ does not promote sparsity as expected; instead, for sufficiently large $\lambda$, both optimal factor Laplacians become fully dense with strictly negative off-diagonal entries.
\begin{theorem}\label{thm:l1_sol}
	Let $S\in\mathbb{S}^{ts}_+$ be defined in \eqref{eq:def_S}. For any $\lambda>0$, problem \eqref{eq:KSv2} admits a unique optimal solution, denoted by $(\Gamma_{\lambda},\Omega_{\lambda})$. Furthermore, there exists $\bar{\lambda}>0$ such that for all $\lambda > \bar{\lambda}$, the solution $(\Gamma_{\lambda},\Omega_{\lambda})$ satisfies
	\begin{align}\label{eq: bound_gamma_omega}
		\begin{aligned}
			&({\Gamma}_{\lambda})_{ij}< - \frac{1+\sqrt{ts}}{2\lambda t(s+\sqrt{ts})} <0,\quad i,j= 1,\dots, t,\ i\neq j,
			\\
			&(\Omega_{\lambda})_{ij} < - \frac{1+\sqrt{ts}}{2\lambda s(t+\sqrt{ts})}<0,\quad i,j = 1,\dots, s,\ i\neq j.
		\end{aligned}
	\end{align}
\end{theorem}
\begin{proof}
	To analyze the solution of problem \eqref{eq:KSv2}, we work with its equivalent formulation \eqref{pr:KS-L1}, and consider a relaxed problem obtained by removing the nonpositivity constraints:
	\begin{equation}\label{pr:KS-L1-reduce}
		\begin{aligned}
			\min_{\Gamma \in \mathbb{S}^{t}_{+},\, \Omega \in \mathbb{S}^{s}_{+}} \quad
			& -\log\det(\Omega \oplus \Gamma + J_{ts}) + \langle \Gamma, R+s\lambda I_t \rangle + \langle \Omega, W + t \lambda I_s \rangle \\
			{\rm s.t.} \quad \quad \ \ &  \Gamma {1}_t = {0}_t,\ \Omega {1}_s = {0}_s.
		\end{aligned}
	\end{equation}
	By Lemma~\ref{lm:KSl1-sol-uniqueness}, both problems \eqref{pr:KS-L1} and \eqref{pr:KS-L1-reduce} have a unique optimal solution for any $\lambda>0$.
	With the reparameterization $\epsilon = 1/\lambda$, we show that for sufficiently
	small~$\epsilon$, the solution of this relaxed problem \eqref{pr:KS-L1-reduce} automatically satisfies the nonpositivity constraint and therefore also solves the original problem \eqref{eq:KSv2}.
	
	We first characterize the optimal solution of \eqref{pr:KS-L1-reduce} via its Karush--Kuhn--Tucker (KKT) conditions. By \cite[Corollary 28.3.1]{rockafellar1997convex}, $(\Gamma(\epsilon),\Omega(\epsilon))$ is optimal to problem \eqref{pr:KS-L1-reduce} if and only if there exist multipliers $u=u(\epsilon)\in\mathbb{R}^t$ and $v=v(\epsilon)\in \mathbb{R}^s$ such that
	\begin{align}\label{eq:stationary_Gamma}
		\left\{
		\begin{aligned}
			&-\D_1  ( K(\epsilon)^{-1} )+R+\frac{s}{\epsilon} I_t + \frac{1}{2}(u{ {1}_t}^\top +  {1}_tu^\top) = {0}_{t\times t} ,\\
			&-\D_2 (K(\epsilon)^{-1} )+W+\frac{t}{\epsilon} I_s + \frac{1}{2}(v{ {1}_s}^\top +  {1}_sv^\top) = {0}_{s\times s} ,\\
			&\ \Gamma(\epsilon)  {1}_t = {0}_t,\ \Omega(\epsilon)  {1}_s = {0}_s,
		\end{aligned}\right.
	\end{align}
	where $K(\epsilon):=\Omega(\epsilon)\oplus\Gamma(\epsilon)+J_{ts}$. Here, the  operators $\D_1$ and $\D_2$ are defined for a block matrix \(Y = (Y^{ij})_{i,j=1}^s \in \mathbb{R}^{ts\times ts}\) with \(Y^{ij} \in \mathbb{R}^{t\times t}\) as follows:
	\begin{align*}
		\D_1(Y) :=  \sum_{i=1}^s Y^{ii}, \qquad
		(\D_2(Y))_{ij} := &\ \tr(Y^{ij}), \quad i,j =1,\dots,s.
	\end{align*}
	We note that the domain of the log-determinant function implicitly requires the positive definiteness $K(\epsilon) \in\mathbb{S}^{ts}_{++}$. Combined with the zero row-sum constraints, this implies that $\Gamma(\epsilon)$ and $\Omega(\epsilon)$ have ranks $t-1$ and $s-1$, respectively.
	
	Next, we introduce the scaled matrices
	$$
	\tilde{\Gamma}(\epsilon) = \frac{1}{\epsilon} {\Gamma}(\epsilon), \quad  \tilde{\Omega}(\epsilon) = \frac{1}{\epsilon} {\Omega}(\epsilon).
	$$
	Let the eigen-decompositions of $\tilde{\Gamma}(\epsilon)$ and
	$\tilde{\Omega}(\epsilon)$ be
	\[
	\tilde{\Gamma}(\epsilon)
	=  \tilde{P}(\epsilon)\,\mathrm{Diag}(\sigma(\epsilon))\,\tilde{P}(\epsilon)^\top,\qquad
	\tilde{\Omega}(\epsilon)
	=\tilde{Q}(\epsilon)\,\mathrm{Diag}(\mu(\epsilon))\,\tilde{Q}(\epsilon)^\top,
	\]
	where the eigenvalues satisfy
	\[ 
	0=\sigma_1(\epsilon)<\sigma_2(\epsilon)\le\cdots\le\sigma_t(\epsilon),\qquad 0=\mu_1(\epsilon)<\mu_2(\epsilon)\le\cdots\le\mu_s(\epsilon),
	\]
	and the corresponding eigenvectors are given by $\tilde{P}(\epsilon)= [ \frac{1}{\sqrt{t}}  {1}_t,\ P(\epsilon)]\in\mathbb{R}^{t\times t}$, $\tilde{Q}(\epsilon)=[\frac{1}{\sqrt{s}}{1}_s,\ Q(\epsilon)]\in\mathbb{R}^{s\times s}$. Here, $P(\epsilon)\in\mathbb{R}^{t\times(t-1)}$ and $Q(\epsilon)\in\mathbb{R}^{s\times(s-1)}$ have orthonormal columns spanning the subspaces orthogonal to ${1}_t$ and ${1}_s$, respectively. By the eigen-decomposition of Kronecker sum \cite[Theorem~4.4.5]{horn1994topics}, we obtain
	\begin{align*}
		\tilde{\Omega}(\epsilon) \oplus\tilde{\Gamma}(\epsilon) =
		\Big(\tilde{Q}(\epsilon)\otimes \tilde{P}(\epsilon)\Big)
		\Big[ \Diag{\mu(\epsilon)} \oplus \Diag{\sigma(\epsilon)} \Big]
		\Big(\tilde{Q}(\epsilon)\otimes \tilde{P}(\epsilon)\Big)^\top.
	\end{align*}
	Since $K(\epsilon) = \epsilon (\tilde{\Omega}(\epsilon) \oplus\tilde{\Gamma}(\epsilon)) + J_{ts}$, we have
	\begin{align*}
		K(\epsilon)^{-1}\!  =\! \big(\tilde{Q}(\epsilon)\!\otimes\!\tilde{P}(\epsilon)\big)\!
		\big[ \Diag{\epsilon  \mu(\epsilon)} \!\oplus\! \Diag{\epsilon  \sigma(\epsilon)}\!+\! \Diag{1,0,\dots,0}\big]^{-1} \!
		\big(\tilde{Q}(\epsilon)\!\otimes\!\tilde{P}(\epsilon)\big)^\top.
	\end{align*}
	Substituting this into the first equation of KKT system \eqref{eq:stationary_Gamma} gives
	\begin{align*}
		- \tilde{P}(\epsilon)
		\operatorname{Diag}\Big( 1\!+\!\sum_{j=2}^{s} \frac{1}{\epsilon \mu_j(\epsilon)},  r(\epsilon)  \Big) \tilde{P}(\epsilon)^\top \!+\! R \!+\! \frac{s}{\epsilon} I_t \!+\! \frac{1}{2}(u{ {1}_t}^\top \!+\!  {1}_t u^\top) = {0}_{t\times t} ,
	\end{align*}
	where
	$\displaystyle
		r(\epsilon) := \Big(\sum_{j=1}^{s} \frac{1}{\epsilon\mu_j(\epsilon)+\epsilon\sigma_2(\epsilon)}, \ \dots, \ \sum_{j=1}^{s} \frac{1}{\epsilon\mu_j(\epsilon)+\epsilon\sigma_t(\epsilon)}\Big) \in\mathbb{R}^{t-1}$.
	Multiplying it from the left by $P(\epsilon)^\top$ and from the right by $P(\epsilon)$ yields
	\begin{align*}
		- \Diag{r(\epsilon)} + P(\epsilon)^\top  R P(\epsilon) + \frac{s}{\epsilon} I_{t-1} = {0}_{(t-1)\times (t-1)}.
	\end{align*}
	Since $P(\epsilon)$ has orthonormal columns, it is bounded. Multiplying both sides by $\epsilon$ and letting $\epsilon \to 0$, the term $\epsilon P(\epsilon)^\top R P(\epsilon)$ vanishes, yielding
	\begin{align*}
		\lim_{\epsilon\to 0}  \epsilon \, r(\epsilon) = {s} {1}_{t-1}.
	\end{align*}
	Combining this result with the definition of $r(\epsilon)$, we obtain
	\begin{align}\label{eq:limit_sigma}
		\lim_{\epsilon \to 0} \sum_{j=1}^{s} \frac{1}{\mu_j(\epsilon)+\sigma_i(\epsilon)} = s,\quad \forall \, i=2,\dots,t.
	\end{align}
	This also implies that the eigenvalues $\sigma_i(\epsilon),i=2,\dots,t$ are bounded as $\epsilon \to 0$.
	
	Applying an analogous argument to the second equation of \eqref{eq:stationary_Gamma}, we obtain
	\begin{align*}
		- \tilde{Q}(\epsilon) \operatorname{Diag}\Big(  1+\sum_{i=2}^{t} \frac{1}{\epsilon \sigma_i(\epsilon)},  \rho(\epsilon)   \Big) \tilde{Q}(\epsilon)^\top +W+\frac{t}{\epsilon} I_s + \frac{1}{2}(v{ {1}_s}^\top +  {1}_s v^\top) = {0}_{s\times s} ,
	\end{align*}
	where
	$ \displaystyle\rho(\epsilon) := \Big(\sum_{i=1}^{t} \frac{1}{\epsilon\mu_2(\epsilon)+\epsilon\sigma_i(\epsilon)},\ \dots,\ \sum_{i=1}^{t} \frac{1}{\epsilon\mu_s(\epsilon)+\epsilon\sigma_i(\epsilon)}\Big) \in\mathbb{R}^{s-1}$. Multiplying this from the left by $Q(\epsilon)^\top$ and from the right by $Q(\epsilon)$ yields
	\begin{align*}
		- \Diag{\rho(\epsilon)} + Q(\epsilon)^\top  W Q(\epsilon) + \frac{t}{\epsilon} I_{s-1} = {0}_{(s-1)\times (s-1)}.
	\end{align*}
	Following the same analysis as before, we obtain that 
	\begin{align}\label{eq:limit_mu}
		\lim_{\epsilon \to 0} \sum_{i=1}^{t} \frac{1}{\mu_j(\epsilon) + \sigma_i(\epsilon)}
		= t,\quad \forall\,j = 2, \dots, s.
	\end{align}
	Hence, the eigenvalues $\mu_j(\epsilon),j = 2, \dots, s$ are bounded as $\epsilon \to 0$.
	
	Let $\{(\sigma(\epsilon_k),\mu(\epsilon_k))\}$ be a convergent subsequence of the bounded sequence $\{(\sigma(\epsilon),\mu(\epsilon))\}$, and denote its limit by $(\sigma^\infty, \mu^\infty)$. It follows from \eqref{eq:limit_sigma} that
	\begin{align*}
		\sum_{j=1}^{s} \frac{1}{\mu^\infty_j+\sigma^\infty_i} = s,\quad \forall \, i=2,\dots,t.
	\end{align*}
	Noting that the function $x \mapsto \sum_{j=1}^s \frac{1}{\mu^\infty_j+x}$ is strictly decreasing on $x>0$, we must have
	\begin{align*}
		\sigma^\infty_2  =\sigma^\infty_3= \cdots= \sigma^\infty_t =:\sigma^*>0.
	\end{align*}
	By applying an analogous argument to \eqref{eq:limit_mu}, we similarly obtain
	\begin{align*}
		& \sum_{i=1}^{t} \frac{1}{\mu^\infty_j + \sigma^\infty_i}
		= t,\  \forall\,j = 2, \dots, s, \quad \mbox{and} \quad \mu^\infty_2  =\mu^\infty_3= \cdots= \mu^\infty_{s} =:\mu^*>0.
	\end{align*}
	Recalling that $\sigma^\infty_1 = \mu^\infty_1 = 0$, the limit pair $(\sigma^*, \mu^*)$ then satisfies the system
	\begin{align*}
		\frac{1}{\sigma^*} + \frac{s-1}{\sigma^*+\mu^*} = s,\qquad \frac{1}{\mu^*} + \frac{t-1}{\sigma^*+\mu^*} = t.
	\end{align*}
	It admits the unique solution
	\begin{align*}
		\sigma^* = \frac{1+\sqrt{ts}}{s + \sqrt{ts}}, \qquad \mu^* = \frac{1+\sqrt{ts}}{t+\sqrt{ts}}.
	\end{align*}
	Thus, the entire sequence $\{(\sigma(\epsilon),\mu(\epsilon))\}$ converges to \( ((0,\sigma^*{1}_{t-1}),(0,\mu^*{1}_{s-1})) \) as $\epsilon \to 0$.
	
	With the eigenvalues now characterized, we can determine the limiting structure of the scaled matrices $\tilde{\Gamma}(\epsilon)$ and $\tilde{\Omega}(\epsilon)$. Using the spectral decomposition and the fact that $\sigma_1(\epsilon)=0$ for all $\epsilon$, we can write
	\begin{align*}
		\tilde{\Gamma}(\epsilon) &=  P(\epsilon) \Diag{\sigma_{2:t}(\epsilon)} P(\epsilon)^\top \\
        &= \sigma^*  P(\epsilon) P(\epsilon)^\top +   P(\epsilon) \Diag{\sigma_{2:t}(\epsilon) - \sigma^*{1}_{t-1}}P(\epsilon)^\top.
	\end{align*}
	Observing that $\sigma_i(\epsilon) \to \sigma^*$, $i=2,\ldots,t$, the second term vanishes as $\epsilon \to 0$. Together with the fact that $P(\epsilon) P(\epsilon)^\top =I_t - J_t$ for all $\epsilon$, we conclude that
	\begin{align*}
		\lim_{\epsilon \to 0} \tilde{\Gamma}(\epsilon) = \sigma^* (I_t-J_t).
	\end{align*}
	An analogous argument on $\tilde{\Omega}(\epsilon)$ yields
	$ \displaystyle
	\lim_{\epsilon \to 0} \tilde{\Omega}(\epsilon) = \mu^* (I_s-J_s)$. These immediately imply that all off-diagonal entries of $\tilde{\Gamma}(\epsilon)$ and $\tilde{\Omega}(\epsilon)$ remain negative for sufficiently small $\epsilon$. Hence, there exists $\bar{\epsilon}>0$ such that
	\begin{align*}
		&(\tilde{\Gamma}(\epsilon))_{ij} <  -\frac{\sigma^*}{2t} , \quad i,j= 1,\dots, t,\ i \neq j, \\
		&(\tilde{\Omega}(\epsilon))_{ij}  <  -\frac{\mu^*}{2s}, \quad i,j= 1,\dots, s,\ i \neq j,
	\end{align*}
	for all $0<\epsilon<\bar{\epsilon}$. Using $\Gamma(\epsilon)=\epsilon\tilde{\Gamma}(\epsilon)$,
	$\Omega(\epsilon)=\epsilon\tilde{\Omega}(\epsilon)$, and the expressions for $\sigma^*$ and $\mu^*$, we obtain that
	\begin{align*}
		&(\Gamma(\epsilon))_{ij}< - \frac{\epsilon(1+\sqrt{ts})}{2t(s+\sqrt{ts})} <0,\quad i,j= 1,\dots, t,\ i\neq j,
		\\
		&(\Omega(\epsilon))_{ij} < - \frac{\epsilon(1+\sqrt{ts})}{2s(t+\sqrt{ts})}<0,\quad i,j = 1,\dots, s,\ i\neq j,
	\end{align*}
	for all $0<\epsilon<\bar{\epsilon}$. Therefore, for all $\lambda>\bar{\lambda}:=1/\bar{\epsilon}$, the solution of the relaxed problem \eqref{pr:KS-L1-reduce} automatically satisfies the off-diagonal nonpositivity constraint, and hence is also the unique solution of the original problem~\eqref{eq:KSv2}.  In particular,
	$(\Gamma_\lambda,\Omega_\lambda) =  (\Gamma(1/\lambda),\,\Omega(1/\lambda))$
	satisfies~\eqref{eq: bound_gamma_omega}. This completes the proof.
    \qed
\end{proof}

Theorem~\ref{thm:l1_sol} reveals a critical limitation of the $\ell_1$-regularized model \eqref{eq:KSv2}. Contrary to standard intuition, a sufficiently large penalty parameter does not promote sparsity but instead forces the solution toward fully connected factor graphs. This creates a dilemma for the model: small values of $\lambda$ may be insufficient to induce sparsity, while large values of $\lambda$ result in  dense solutions. Consequently, the effective parameter range capable of recovering a meaningful sparse solution may be limited.

\begin{figure}[h]
	\begin{minipage}[c]{0.20\textwidth}
		\centering
		\includegraphics[width=0.95\textwidth]{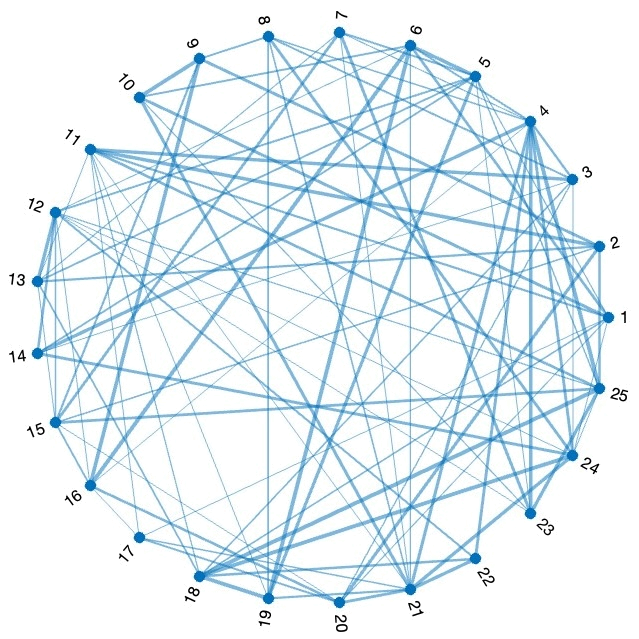} 
		{\footnotesize $\rho=30\%$} \\
		{True $\Omega$ }
	\end{minipage}%
	\begin{minipage}{0.52\textheight}
		\centering
		\begin{subfigure}[b]{0.52\textheight}
			\begin{subfigure}[b]{0.22\textwidth}
				\centering
				\includegraphics[width=\textwidth]{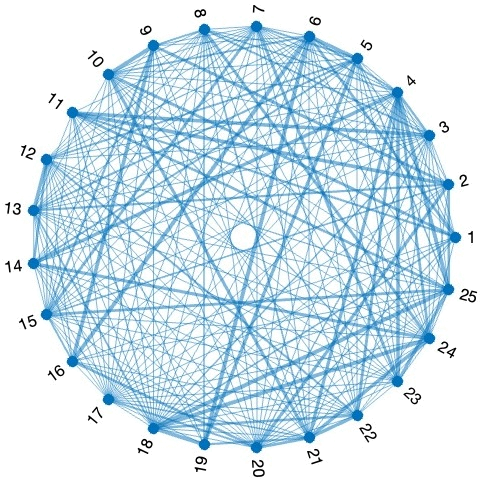}
				{\footnotesize $\rho=75\%$}
			\end{subfigure}
            \,
			\begin{subfigure}[b]{0.22\textwidth}
				\centering
				\includegraphics[width=\textwidth]{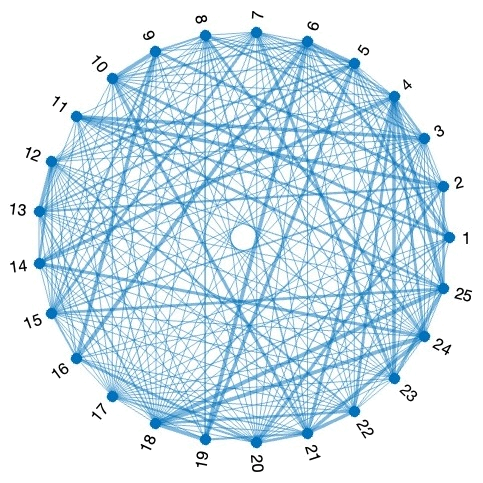}
				{\footnotesize $\rho=75\%$}
			\end{subfigure}
			\,
			\begin{subfigure}[b]{0.22\textwidth}
				\centering
				\includegraphics[width=\textwidth]{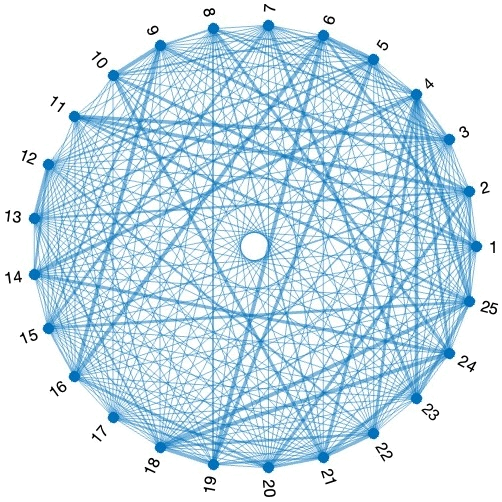}
				{\footnotesize $\rho=89\%$}
			\end{subfigure}
			\,
			\begin{subfigure}[b]{0.22\textwidth}
				\centering
				\includegraphics[width=\textwidth]{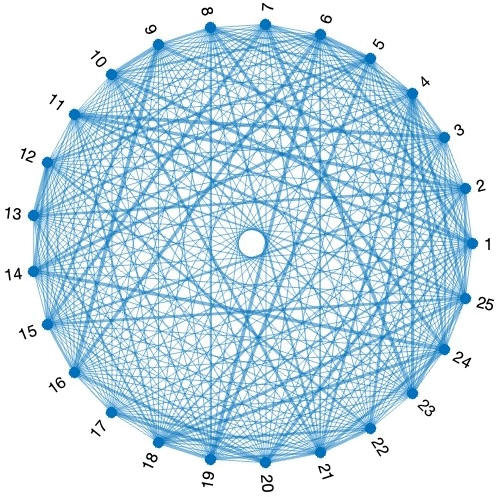}
				{\footnotesize $\rho=100\%$}
			\end{subfigure}
			\caption{The $\ell_1$-regularized solution  ${\Omega}$ from \eqref{eq:KSv2}
			}\label{subfig:obs_l1}
		\end{subfigure}
		\\
		\begin{subfigure}[b]{0.52\textheight}
			\begin{subfigure}[b]{0.22\textwidth}
				\centering
				\includegraphics[width=\textwidth]{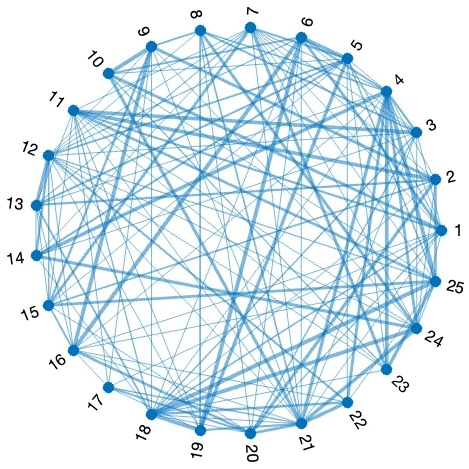}
				{\footnotesize $\rho=47\%$}
			\end{subfigure}
			\,
			\begin{subfigure}[b]{0.22\textwidth}
				\centering
				\includegraphics[width=\textwidth]{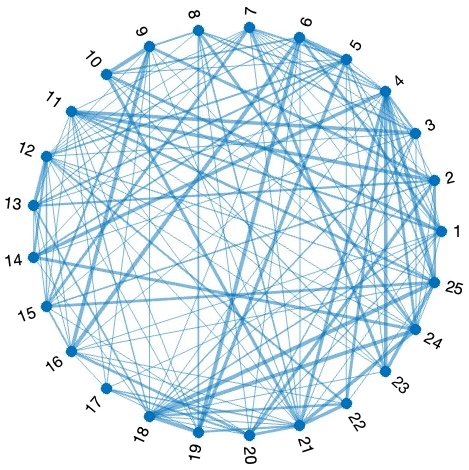}
				{\footnotesize $\rho=47\%$}
			\end{subfigure}
			\,
			\begin{subfigure}[b]{0.22\textwidth}
				\centering
				\includegraphics[width=\textwidth]{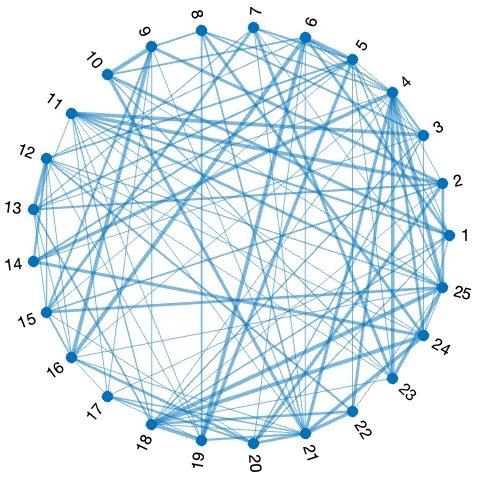}
				{\footnotesize $\rho=39\%$}
			\end{subfigure}
			\,
			\begin{subfigure}[b]{0.22\textwidth}
				\centering
				\includegraphics[width=\textwidth]{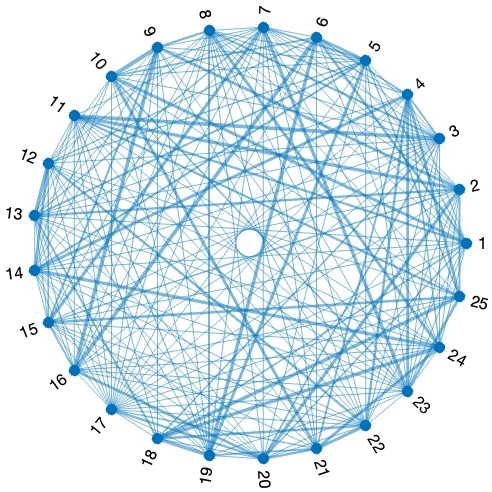}
				{\footnotesize $\rho=69\%$}
			\end{subfigure}
			\caption{The MCP-regularized solution  ${\Omega}$ from \eqref{eq:KS-nonconvex0}
			}\label{subfig:obs_mcp}
		\end{subfigure}
	\end{minipage}
	\caption{Comparison of the true $\Omega$ with estimates from (a) KS-L1 and (b) KS-MCP (with $\nu=1.5$). From left to right, the panels correspond to parameters $\lambda \in \{10^{-7}, 10^{-5}, 10^{-3}, 10^{-1}\}$. The value $\rho$ denotes the edge density.}
	\label{fig:observation}
\end{figure}

To empirically validate this phenomenon and motivate the use of nonconvex regularization, we compare the $\ell_1$-regularized model (KS-L1) and the MCP-regularized model (KS-MCP) on synthetic data with dimensions $(t, s, n) = (25, 25, 6250)$. We first generated the ground truth matrices $\Gamma$ and $\Omega$ as Laplacians of connected graphs  using an Erd\H os-R\'enyi graph model with an edge probability of $0.3$, resulting in approximately $30\%$ non-zero off-diagonal entries. The edge weights were sampled uniformly from the interval $[0.1, 3]$. We then sampled $n=6250$ observations from the IGMRF: $\text{vec}(Z) \sim \mathcal{N}({0}_{ts}, (\Omega \oplus \Gamma)^{\dagger})$,  where $(\cdot)^\dagger$ denotes the Moore--Penrose pseudoinverse. Such constructions are standard in Laplacian-constrained Gaussian graphical models \cite{egilmez2017graph,ying2020nonconvex}.

Figure~\ref{fig:observation} illustrates the recovery of $\Omega$ across four representative penalty parameters $\lambda \in \{10^{-7}, 10^{-5}, 10^{-3}, 10^{-1}\}$. As shown in Figure~\ref{fig:observation}(\subref{subfig:obs_l1}), KS-L1 fails to yield a meaningful sparse structure. Instead of promoting sparsity, increasing $\lambda$ causes the edge density to rise from $75\%$ to $100\%$, consistent with our theoretical analysis.
This demonstrates the practical difficulty of selecting a $\lambda$ that recovers the ground truth sparsity using the $\ell_1$ penalty. In sharp contrast, Figure~\ref{fig:observation}(\subref{subfig:obs_mcp}) demonstrates that KS-MCP consistently yields sparse estimates across the tested $\lambda$ range (density between $39\%$ and $69\%$). This indicates that nonconvex regularization provides a broader effective parameter range, making the identification of meaningful sparse structures feasible in practice.

\subsection{Recovery of sparsity in MCP regularization}
We give sufficient conditions under which KS-MCP achieves exact edge recovery and enjoys the oracle property. As a byproduct, we also derive a finite-sample bound on the precision estimation error.

For a symmetric adjacency matrix $A\in\{0,1\}^{d\times d}$, we define its associated edge set as
\begin{equation}\label{eq:def_edge_set}
    \mathcal E=\{(i,j)\mid A_{ij}=1,\ i<j\}.
\end{equation}
Let $\mathcal E_t$ and $\mathcal E_s$ be the edge sets associated with the prescribed adjacency patterns $A_t$ and $A_s$, respectively.
\begin{theorem}\label{thm:MCP_sparse_recovery} 
Let \(\Gamma_0\in\mathcal L^t\) and \(\Omega_0\in\mathcal L^s\) be the true Laplacians of connected graphs with respective edge sets \(\mathcal E_t^0\subseteq\mathcal E_t\) and \(\mathcal E_s^0\subseteq\mathcal E_s\). Suppose that
\[
\operatorname{vec}(Z)\sim\mathcal N(0_{ts},(\Omega_0\oplus\Gamma_0)^\dagger).
\]
Given \(n\) i.i.d. copies of \(Z\), let \(S,R,W\) be defined in \eqref{eq:def_S} and \eqref{eq:covariance_matrices}, and set \(R_0=\mathbb E[ZZ^\top]\) and \(W_0=\mathbb E[Z^\top Z]\). Define
\[
\eta=\|\Pi_{\mathrm{prior}}(R-R_0,W-W_0)\|,
\]
where \(\Pi_{\mathrm{prior}}\) denotes the orthogonal projection onto the linear span of \(\mathcal L^t(A_t)\times\mathcal L^s(A_s)\). Fix $\nu>1$ in~\eqref{fct-MCP}. There exist
\begin{alignat*}{2}
r &= r(\Gamma_0,\Omega_0)>0,
  &\qquad \kappa
  &= \kappa(\Gamma_0,\Omega_0,A_t,A_s)>0,\\
\lambda_{\mathrm{low}} &= \lambda_{\mathrm{low}}(\Gamma_0,\Omega_0,A_t,A_s,R,W,\nu),
  &\qquad \lambda_{\mathrm{up}}
  &= \lambda_{\mathrm{up}}(\Gamma_0,\Omega_0,A_t,A_s,\eta,\nu),
\end{alignat*}
specified in the proof, such that if
\begin{equation*} 
\eta<\kappa r/2, \qquad  \lambda_{\mathrm{low}}<\lambda<\lambda_{\mathrm{up}},
\end{equation*}
then problem \eqref{eq:KS-nonconvex0} with MCP admits a unique global optimal solution
$(\widehat\Gamma,\widehat\Omega)$ satisfying the following properties:
    \begin{enumerate}[label={\rm (\roman*)}]
        \item \textbf{Exact edge recovery.}
        The edge sets of $\widehat\Gamma$ and $\widehat\Omega$ coincide with
        $\mathcal E_t^0$ and $\mathcal E_s^0$, respectively;

        \item \textbf{Oracle property.}
        The pair $(\widehat\Gamma,\widehat\Omega)$ is the unique optimal solution of the following oracle unpenalized problem
        \[
         \min_{\Gamma\in\mathcal L^t(A_t^0),\,\Omega\in\mathcal L^s(A_s^0)}-\log\det(\Omega\oplus\Gamma+J_{ts})+\langle\Omega\oplus\Gamma,S\rangle,
        \]
		where $A_t^0$ and $A_s^0$ are the binary adjacency matrices associated with the true Laplacians $\Gamma_0$ and $\Omega_0$, respectively;
		
        \item \textbf{Precision estimation error.}
        Let $t_0=(|\mathcal E_t^0|+|\mathcal E_s^0|)\log 5$. There exists $C=C(\Gamma_0,\Omega_0)>0$ such that, for any $\delta\in(0,1)$, with probability at least $1-\delta$, the above conditions imply
        \begin{equation*}
            \|(\widehat\Omega\oplus\widehat\Gamma)-(\Omega_0\oplus\Gamma_0)\|
            \le C\left[\sqrt{\frac{t_0+\log(2/\delta)}{n}}+\frac{t_0+\log(2/\delta)}{n}\right].
        \end{equation*}
    \end{enumerate}
\end{theorem}

The proof is provided in Appendix~\ref{pf:MCP_sparse_recovery}. Theorem~\ref{thm:MCP_sparse_recovery} allows the prior to include extra edges. If the prior is exact, i.e., $\mathcal E_t=\mathcal E_t^0$ and $\mathcal E_s=\mathcal E_s^0$, then
$\lambda_{\mathrm{low}}=0$. When the prior omits some true edges, Remark~\ref{rem:ks-mcp-retained-edges} in Appendix~\ref{pf:MCP_sparse_recovery} gives sufficient conditions for recovering the remaining true edges.

The upper bound on $\lambda$ ensures that all true edges are retained with estimated weights exceeding $\nu\lambda$, where MCP is constant. The lower bound then ensures that all spurious candidate edges are eliminated. The admissible interval for $\lambda$  is nonempty for sufficiently small $\eta$.

\begin{figure}[H]
\vspace{-0.5cm}
	\centering
	\includegraphics[width=0.9\textwidth]{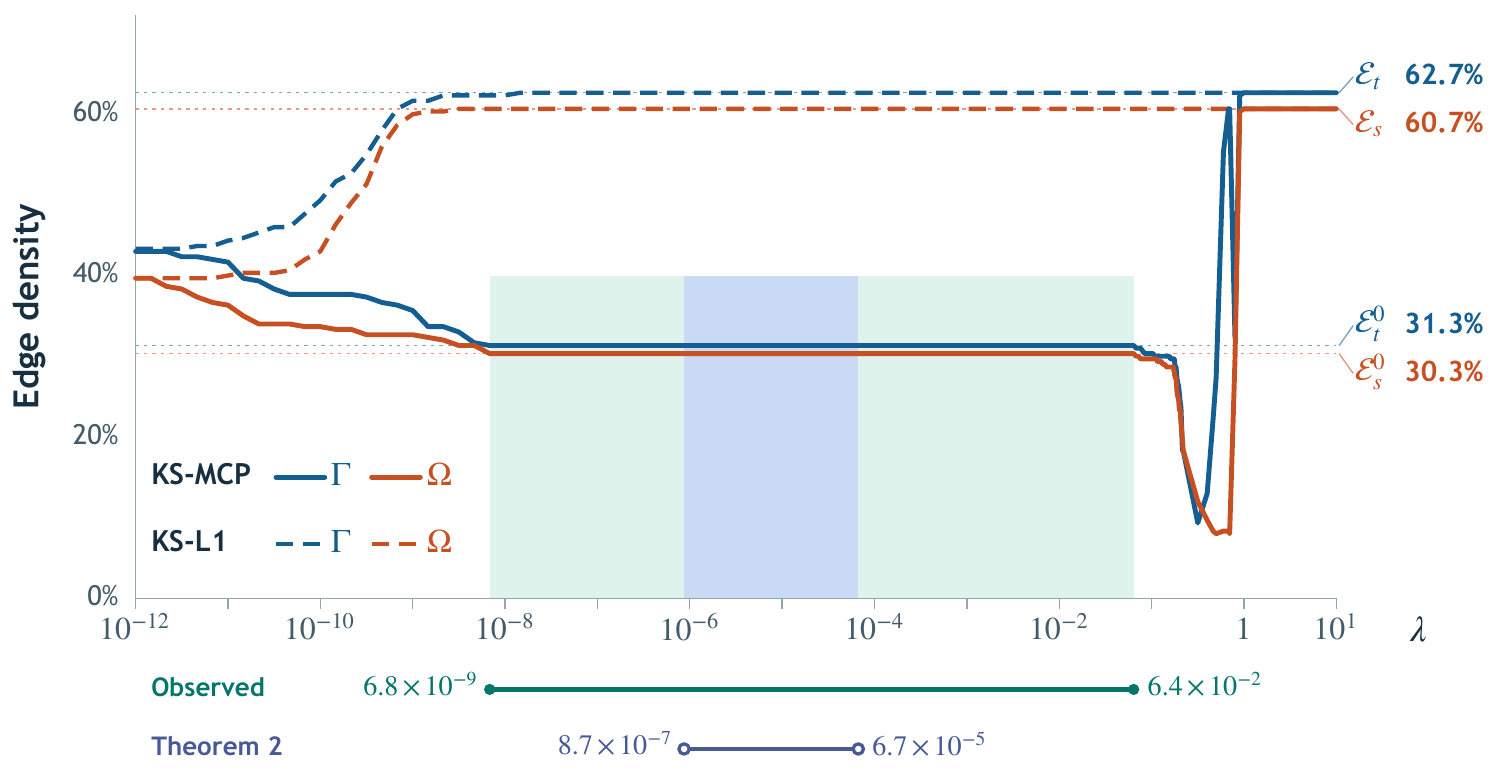}
	\caption{Estimated edge densities of KS-L1 and KS-MCP ($\nu=1.5$) against $\lambda$. The shaded green region indicates the observed range of $\lambda$ for exact edge recovery by KS-MCP, with the sufficient interval by Theorem~\ref{thm:MCP_sparse_recovery}  in blue.}
	\label{fig:mcp_lambda_range}
\end{figure}

To illustrate this  interval, we use the same true Laplacians  and sample data as in Figure~\ref{fig:observation}. Following Section~\ref{sec:alg_comparasion}, we construct
$\mathcal E_t$ and $\mathcal E_s$ such that $\mathcal E_t^0\subseteq\mathcal E_t$,
$\mathcal E_s^0\subseteq\mathcal E_s$, $|\mathcal E_t|=2|\mathcal E_t^0|$, and
$|\mathcal E_s|=2|\mathcal E_s^0|$.  To ensure a sufficiently small $\eta$, we update
$(R,W)$ defined in \eqref{eq:covariance_matrices} via
\[
(R,W)\leftarrow (R_0,W_0)+10^{-8}
{(R-R_0,W-W_0)}/{\|(R-R_0,W-W_0)\|}.
\]

Figure~\ref{fig:mcp_lambda_range} compares KS-L1 and KS-MCP ($\nu=1.5$) over $\lambda\in[10^{-12},10]$. Evaluating the theoretical bounds in Theorem~\ref{thm:MCP_sparse_recovery} yields $(\lambda_{\mathrm{low}},\lambda_{\mathrm{up}}) \approx(8.7\times10^{-7},6.7\times10^{-5})$. In practice, KS-MCP achieves exact edge recovery over a substantially wider range of $\lambda$, from $6.8\times 10^{-9}$
to $6.4\times 10^{-2}$, suggesting that the theoretical bounds are conservative. Over the same range, KS-L1 selects all candidate edges in both graphs for $\lambda>10^{-8}$. These results demonstrate  the effectiveness of MCP in sparsity recovery across a wide range of $\lambda$ values.

\subsection{Edge-based parametrization of nonconvex model}
To solve \eqref{eq:KS-nonconvex0} efficiently,  we introduce an edge-based parametrization that transforms the complex Laplacian structural constraints into simple non-negativity constraints.

Given a symmetric adjacency matrix $A \in \{0,1\}^{d \times d}$ with its associated edge set $\mathcal E$ defined in \eqref{eq:def_edge_set}, we represent the edge weights by $w=(w_{(i,j)})_{(i,j)\in\mathcal{E}} \in \mathbb{R}^{|\mathcal{E}|}$. Let $B\in\mathbb{R}^{d\times |\mathcal{E}|}$ denote the node-arc incidence matrix, where each column corresponding to an edge $(i,j)\in\mathcal{E}$ is given by $B_{:,(i,j)} = e_i - e_j$, and $\{e_i \}_{i=1}^d$ are the standard basis vectors in $\mathbb{R}^d$. We define the linear operator $\mathcal{A}^*: \mathbb{R}^{|\mathcal{E}|}\to\mathbb{S}^d$, which maps an edge-weight vector to its corresponding Laplacian matrix:
\begin{equation*}
	\mathcal{A}^*w = B\operatorname{Diag}(w)B^\top, \quad  \forall \   w\in\mathbb{R}^{|\mathcal{E}|}.
\end{equation*}
Its adjoint operator $\mathcal{A}:\, \mathbb{S}^d \to \mathbb{R}^{|\mathcal{E}|}$ is then given by
\begin{equation}\label{def-Amap}
	\mathcal{A}X = \operatorname{diag}(B^\top XB), \quad \forall \  X \in\mathbb{S}^d.
\end{equation}
It follows that $\mathcal{A}^*w \in \mathcal{L}^d (A)$ if and only if the weights are nonnegative, i.e., $w\in\mathbb{R}^{|\mathcal{E}|}_+$. This is evident from the explicit entry-wise expansion:
\begin{equation*}
(\mathcal A^*w)_{ij}=
\left\{
\begin{array}{ll}
\sum\limits_{k:\,(i,k)\in\mathcal E} w_{(i,k)}
+\sum\limits_{k:\,(k,i)\in\mathcal E} w_{(k,i)},
& \text{if } i=j,\\
-w_{(i,j)}, & \text{if } (i,j)\in\mathcal E,\\
-w_{(j,i)}, & \text{if } (j,i)\in\mathcal E,\\
0, & \text{otherwise}.
\end{array}
\right.
\end{equation*}

We now apply this parametrization to  problem \eqref{eq:KS-nonconvex0}. Let $A_t \in \{0,1\}^{t \times t} $ and $A_s \in \{0,1\}^{s \times s}$ be prior symmetric adjacency matrices for the row and column graphs, respectively. We assume that both candidate graphs are connected. We define their corresponding edge sets $\mathcal{E}_t$ and $\mathcal{E}_s$ as in \eqref{eq:def_edge_set} and the associated linear maps $\cA_t$ and $\cA_s$ as in \eqref{def-Amap}. Accordingly, the Laplacian matrices $\Gamma\in \mathcal{L}^t (A_t)$ and $\Omega\in \mathcal{L}^s (A_s)$ admit the parametrizations:
$$    
\Gamma = \mathcal{A}_t^* \gamma, \quad \Omega = \mathcal{A}_s^* \omega \quad \text{with} \quad \gamma \in \mathbb{R}^{|\mathcal{E}_t|}_+, \quad \omega \in \mathbb{R}^{|\mathcal{E}_s|}_+.
$$
By exploiting the KS structure, the regularization term $p$ in~\eqref{eq:KS-nonconvex0} admits the decomposition:
\begin{align*}
	p(\Omega \oplus\Gamma) &= sp(\Gamma) + tp(\Omega)
	= s \lambda\|\mathcal{A}_t^*\gamma\|_{1,\textrm{off}} - sh(\mathcal{A}_t^*\gamma) + t \lambda\|\mathcal{A}_s^*\omega\|_{1,\textrm{off}} - th(\mathcal{A}_s^*\omega)\\[2mm]
	&= \langle  \gamma, 2 s \lambda {1}_{|\mathcal{E}_t|}\rangle  + \langle \omega, 2 t \lambda {1}_{|\mathcal{E}_s|} \rangle - s h (\cA_t^* \gamma) - t h(\cA_s^* \omega),
\end{align*}
where the last equality follows since the off-diagonal $\ell_1$ norm of a Laplacian is simply twice the sum of its edge weights (specifically, $\|\mathcal{A}_t^*\gamma\|_{1,\textrm{off}} = \langle  \gamma,2\cdot {1}_{|\mathcal{E}_t|}\rangle$). Thus, problem~\eqref{eq:KS-nonconvex0} can be equivalently reformulated as
\begin{align}
	\min_{\gamma\in \mathbb{R}^{|\mathcal{E}_t|}_+, \omega \in \mathbb{R}^{|\mathcal{E}_s|}_+ } \left\{
	\begin{aligned}
		&\displaystyle-\log\det(\cA_s^* \omega \oplus \cA_t^* \gamma + J_{ts}) + \langle \gamma, \cA_tR\rangle
		+ \langle \omega, \cA_s W\rangle  \\
		&\displaystyle + \langle  \gamma, 2 s \lambda {1}_{|\mathcal{E}_t|} \rangle  + \langle \omega, 2 t \lambda {1}_{|\mathcal{E}_s| }\rangle - s h (\cA_t^* \gamma) - t h(\cA_s^* \omega) \end{aligned}
	 \right\},
	\label{eq:KS-nonconvex} 
\end{align}
where $R$ and $W$ are sample covariance matrices given by \eqref{eq:covariance_matrices}.

This reformulation offers a significant structural advantage: it eliminates the Laplacian constraints, replacing them by simple nonnegative constraints. Nevertheless, two primary challenges remain. First, the resulting objective remains a DC structure due to the concave term $-h$. Second, the log-determinant term involves a high-dimensional yet coupled matrix of the KS form $\cA_s^* \omega \oplus \cA_t^* \gamma$, which requires careful numerical treatment. In the next section, we develop an algorithmic framework to address these specific challenges.

\section{A difference-of-convex approach}
\label{sec:dc}
Building on the edge-based reformulation, this section presents our proposed algorithm for solving problem~\eqref{eq:KS-nonconvex}. Given the DC structure induced by the nonconvex regularization, a natural choice is the DC Algorithm (DCA). This approach involves linearizing the concave penalty term $-h$, which leads to a sequence of convex subproblems. We develop and analyze an inexact proximal DCA (ipDCA) that incorporates quadratic proximal terms and solves the resulting strongly convex subproblems to a prescribed accuracy. The subproblems are solved by ADMM  in Section~\ref{sec:admm}.

We equivalently write \eqref{eq:KS-nonconvex}  as the following DC minimization problem:
\begin{align}\label{pr:DC-KS-nonconvex}
	\min_{\gamma\in \mathbb{R}^{|\mathcal{E}_t|},\, \omega\in \mathbb{R}^{|\mathcal{E}_s|}} \
	\left\{ \
	F(\gamma,\omega):=  \tilde{f}(\gamma,\omega) - \psi(\gamma) - \phi(\omega)
	\ \right\},
\end{align}
where $\psi(\gamma)  \coloneqq s h(\mathcal{A}^*_t \gamma)$, $ \phi(\omega) \coloneqq t h(\mathcal{A}^*_s\omega) $, and
\begin{align*}
	 \tilde{f}(\gamma, \omega) \coloneqq &\
     -\log\det(\cA_s^* \omega \oplus \cA_t^* \gamma + J_{ts})
     + \langle \gamma, \cA_tR + 2 s \lambda {1}_{|\mathcal{E}_t|} \rangle \\
    & \quad + \langle \omega, \cA_s W  + 2 t \lambda {1}_{|\mathcal{E}_s|} \rangle +\delta_{+}(\gamma) + \delta_+(\omega).
\end{align*}
Here, the function $\tilde{f}$ is closed proper convex, and the functions $\psi$ and $\phi$ are convex and continuously differentiable on  $\mathbb{R}^{|\mathcal{E}_t|}_+$ and $\mathbb{R}^{|\mathcal{E}_s|}_+$, respectively.

The ipDCA iteratively minimizes a strongly convex majorant of the objective function $F$, constructed by linearizing the concave components  $-\psi $ and $-\phi $ at the current estimate $(\gamma^k, \omega^k)$  and adding quadratic proximal terms. Specifically, at iteration $k\ge 0$, the majorized function  $F_k$ is defined as
\begin{equation}\label{def:Fk}
\begin{aligned}
	F_k(\gamma,\omega)
	&\coloneqq \tilde{f}(\gamma,\omega)
	- \langle \gamma, \nabla \psi(\gamma^k) \rangle
	- \langle \omega, \nabla \phi(\omega^k) \rangle \\
	&\quad + \frac{\alpha_k}{2}\|\gamma-\gamma^k\|^2
	+ \frac{\alpha_k}{2}\|\omega-\omega^k\|^2 + C_k,
\end{aligned}
\end{equation}
where $\alpha_k > 0$ is a proximal parameter and $C_k :=  \langle \gamma^k, \nabla \psi(\gamma^k) \rangle - \psi(\gamma^k) + \langle   \omega^k, \nabla\phi(\omega^k) \rangle - \phi(\omega^k)$ collects constant terms independent of $(\gamma, \omega)$.
At each iteration, we approximately minimize $F_k$ subject to a prescribed inexactness criterion. The overall procedure is summarized in Algorithm~\ref{alg:ipDCA}.

\begin{algorithm}[htbp]
	\caption{ipDCA: Inexact proximal DCA for solving problem \eqref{pr:DC-KS-nonconvex}}\label{alg:ipDCA}
	\begin{algorithmic}[1]
		\REQUIRE Given $\lambda>0$, $\nu>1$, $\alpha_0> 0$.
		\INITIALIZATION $(\gamma^0, \omega^0)\in \mathbb{R}^{|\mathcal{E}_t|}_{++}\times \mathbb{R}^{|\mathcal{E}_s|}_{++}$. Set $k \gets0$.
		\REPEAT
		\STATE For $F_k$ defined in \eqref{def:Fk}, compute an approximate solution
		\begin{align}\label{pr:inexact-proximal-DCA}
			(\gamma^{k+1},\omega^{k+1}) \approx \underset{\gamma\in \mathbb{R}^{|\mathcal{E}_t|},\, \omega\in \mathbb{R}^{|\mathcal{E}_s|}}{\arg\min} \ F_k(\gamma,\omega)
		\end{align}
		by Algorithm~\ref{alg:ALM}, such that
		\begin{equation}
			\operatorname{dist}(0,\partial F_k(\gamma^{k+1}, \omega^{k+1})) \leq \frac{\alpha_k}{4}  \| (\gamma^{k+1},\omega^{k+1}) - (\gamma^k,\omega^k) \|.
			\label{eq:inexactness_condition}
		\end{equation}
		\vspace*{-5mm}
		\STATE Set $\alpha_{k+1}\in (0, \alpha_k]$. Set $k\gets k+1$.
		\UNTIL{convergence.}
		\ENSURE{Final edge weights $(\gamma^{k},\omega^{k})$ and  corresponding Laplacians $\Gamma=\mathcal{A}_t^*\gamma^{k}$, $\Omega=\mathcal{A}_s^*\omega^{k}$.}
	\end{algorithmic}
\end{algorithm}

Next, we analyze the convergence properties of the sequence generated by ipDCA (Algorithm~\ref{alg:ipDCA}). We establish that the sequence is bounded and any of its accumulation points is a critical point of problem~\eqref{pr:DC-KS-nonconvex}. Formally, a pair $(\gamma, \omega)$ is called a critical point of~\eqref{pr:DC-KS-nonconvex} if it satisfies the first-order inclusion condition
\begin{equation*}
	(\nabla \psi(\gamma), \nabla \phi(\omega)) \in \partial \tilde{f}(\gamma, \omega).
\end{equation*}
To guarantee convergence, we impose the following nondegeneracy assumption on the sample covariance matrices.
\begin{assumption} 
	\label{ass:nondegenerate_Z}
	The sample covariance matrices $R\in\mathbb{S}^t_+$ and $W\in\mathbb{S}^s_+$ defined in \eqref{eq:covariance_matrices} satisfy
	\begin{align*}
		R_{ii} + R_{jj} - 2R_{ij} > 0, \  \forall\, (i,j) \in \mathcal{E}_t, \  \mbox{and} \  W_{ii} + W_{jj} - 2W_{ij} > 0, \  \forall\, (i,j) \in \mathcal{E}_s.
	\end{align*}
\end{assumption}

By the definition \eqref{eq:covariance_matrices}, Assumption~\ref{ass:nondegenerate_Z} is equivalent to the conditions $\cA_t R\in \mathbb{R}^{|\mathcal{E}_t|}_{++}$ and  $\cA_s W\in \mathbb{R}^{|\mathcal{E}_s|}_{++}$,  since
\begin{align*}
	& (\cA_t R)_{(i,j)}
	= R_{ii} + R_{jj} - 2R_{ij}
	= \frac{1}{n}\sum_{k=1}^n \|Z_{i,:}^{(k)} - Z_{j,:}^{(k)}\|^2, \quad \forall\, (i,j)\in\mathcal{E}_t,
	\\
	& (\cA_s W)_{(i,j)}
	= W_{ii} + W_{jj} - 2W_{ij}
	= \frac{1}{n}\sum_{k=1}^n \|Z_{:,i}^{(k)} - Z_{:,j}^{(k)}\|^2, \quad \forall\, (i,j)\in\mathcal{E}_s.
\end{align*}
Intuitively, this assumption ensures that no pair of connected nodes is observationally indistinguishable across all samples. Specifically, for every edge $(i,j)$ in the row graph $\mathcal{E}_t$, there exists at least one sample $Z^{(k)}$  where the $i$-th and $j$-th rows differ, i.e., $Z^{(k)}_{i,:} \neq Z^{(k)}_{j,:}$. An analogous condition holds for the column graph $\mathcal{E}_s$. This nondegeneracy requirement is  natural and  essential for guaranteeing the convergence of ipDCA.

We are now ready to state our convergence theorem.
\begin{theorem}\label{thm:ipDCA_convergence}
	Let $\{(\gamma^{k}, \omega^{k})\}$ be the sequence generated by Algorithm \ref{alg:ipDCA}. Then the following statements hold.
	\begin{itemize}[itemsep=0.2em]
		\item[{\rm (i)}] For $k=0,1,2,\ldots$, the sequence of objective function values $\{F(\gamma^{k}, \omega^{k})\}$ of problem~\eqref{pr:DC-KS-nonconvex} is nonincreasing and satisfies the sufficient
        descent condition:
		$$
		F(\gamma^{k+1}, \omega^{k+1}) \leq F(\gamma^{k}, \omega^{k}) - \frac{\alpha_k}{4}  \| \gamma^{k+1} - \gamma^k \|^2  - \frac{\alpha_k}{4} \| \omega^{k+1} - \omega^k \|^2 .
		$$
		\item[{\rm (ii)}] Suppose Assumption \ref{ass:nondegenerate_Z} holds, the regularization function $p$ follows the form  in \eqref{eq: p_formula}, and  $\alpha_{\infty} := \lim_{k\to\infty} \alpha_k>0$. Then the sequence $\{(\gamma^k, \omega^k)\}$ is bounded, and every  accumulation point of the sequence is a critical point of problem~\eqref{pr:DC-KS-nonconvex}.
	\end{itemize}
\end{theorem}

\begin{proof}
	{(i)}  Since each $F_k$ is  closed proper convex,  the subdifferential  $\partial F_k$ has a closed graph by \cite[Theorem 24.4]{rockafellar1997convex}. For each $k\geq 0$, the inexactness condition \eqref{eq:inexactness_condition} implies that there exists a vector $\delta^k\in\partial F_k(\gamma^{k+1}, \omega^{k+1})$ such that
	\begin{align}
		\|\delta^k\|\leq \frac{\alpha_k}{4} \| (\gamma^{k+1},\omega^{k+1}) - (\gamma^k,\omega^k)\|.\label{eq:delta_control}
	\end{align}
	By the definition of $F_k$ in \eqref{def:Fk} and the updating step \eqref{pr:inexact-proximal-DCA}, we have that
	\begin{align*}
		&\ F(\gamma^{k},\omega^{k}) = F_k(\gamma^{k},\omega^{k})  \geq F_k(\gamma^{k+1},\omega^{k+1})
		- \langle  (\gamma^{k+1},\omega^{k+1})-(\gamma^k,\omega^k),\delta^k \rangle \\
		\geq &\ F_k(\gamma^{k+1},\omega^{k+1})
		- \|(\gamma^{k+1},\omega^{k+1})-(\gamma^k,\omega^k) \| \ \| \delta^k\|   \\
		\geq &F_k(\gamma^{k+1},\omega^{k+1})- \frac{\alpha_k}{4}\| \gamma^{k+1} - \gamma^k\|^2 - \frac{\alpha_k}{4}\| \omega^{k+1} - \omega^k\|^2\\
		=&\ \tilde{f}(\gamma^{k+1},\omega^{k+1}) - \psi(\gamma^k) -  \phi(\omega^k) - \langle \gamma^{k+1} - \gamma^k,\nabla \psi(\gamma^k) \rangle       \\
		&\ - \langle \omega^{k+1}-\omega^k,\nabla \phi(\omega^k)\rangle +\frac{\alpha_k}{4}\| \gamma^{k+1} - \gamma^k\|^2 +\frac{\alpha_k}{4}\| \omega^{k+1} - \omega^k\|^2\\
		\geq &\ \tilde{f}(\gamma^{k+1},\omega^{k+1}) - \psi(\gamma^{k+1}) -  \phi(\omega^{k+1})  +\frac{\alpha_k}{4}\| \gamma^{k+1} - \gamma^k\|^2 +\frac{\alpha_k}{4}\| \omega^{k+1} - \omega^k\|^2\\
		=&\ F(\gamma^{k+1},\omega^{k+1}) +\frac{\alpha_k}{4}\| \gamma^{k+1} - \gamma^k\|^2 +\frac{\alpha_k}{4}\| \omega^{k+1} - \omega^k\|^2,
	\end{align*}
	where the first inequality follows from the convexity of $F_k$, the third  from \eqref{eq:delta_control}, and the last  from the convexity of the functions $\psi$ and $\phi$.
	
	{(ii)} First, we establish the boundedness of the iterates. By \eqref{eq:KS-nonconvex} and \eqref{pr:DC-KS-nonconvex}, we write $F$ as
    \begin{equation}\label{eq:Fbar}
		F(\gamma,\omega)
		= \bar{F}(\gamma,\omega)
		+ s p(\cA_t^* \gamma)
		+ t p(\cA_s^* \omega),
	\end{equation}
	where $\bar{F}:\mathbb{R}^{|\mathcal{E}_t|} \times \mathbb{R}^{|\mathcal{E}_s|} \to (-\infty, +\infty]$ is defined by
	\[
	\bar{F}(\gamma,\omega)
	:= -\log\det(\cA_s^* \omega \oplus \cA_t^* \gamma + J_{ts}) + \langle \gamma, \cA_t R \rangle + \langle \omega, \cA_s W \rangle + \delta_+(\gamma) + \delta_+(\omega).
	\]
	By Lemma \ref{lemma:recession_cone}, the recession cone of $\bar{F}$ is
	\begin{align*}
		& \{ (\gamma, \omega) \mid \bar{F}0^+(\gamma,\omega)\leq 0 \} \\
		=\ &  \{ (\gamma, \omega)\in \mathbb{R}^{|\mathcal{E}_t|}_+ \times \mathbb{R}^{|\mathcal{E}_s|}_+
		\ \big\vert\ \cA_s^*\omega \oplus \cA_t^*\gamma 
        \in\mathbb{S}^{ts}_+ ,\; \langle \gamma,\cA_t R \rangle + \langle   \omega,\cA_s W \rangle \leq 0 \} \\
		=\ &\{({0}_{|\mathcal{E}_t|},{0}_{|\mathcal{E}_s|})\},
	\end{align*}
	where the last equality holds since Assumption~\ref{ass:nondegenerate_Z} guarantees $\cA_t R\in \mathbb{R}^{|\mathcal{E}_t|}_{++}$ and  $\cA_s W\in \mathbb{R}^{|\mathcal{E}_s|}_{++}$.
	By \cite[Theorem 27.1 \& Theorem 8.4]{rockafellar1997convex}, this implies that all level sets of $\bar{F}$ are bounded.
	Since  $p$ in \eqref{eq: p_formula} is nonnegative, \eqref{eq:Fbar} implies that
    \[
	\{(\gamma,\omega)\mid F(\gamma,\omega) \le \tau\}
	\subseteq
	\{(\gamma,\omega)\mid \bar{F}(\gamma,\omega) \le \tau\},\quad \forall\, \tau\in\mathbb{R}.
	\]
	Hence $F$  has bounded level sets and, in particular, is bounded below. Together with (i), we conclude that the sequence $\{(\gamma^k,\omega^k)\}$ is bounded, and $\{F(\gamma^k, \omega^k)\}$ converges to a finite value. Moreover, since $\lim_{k\to\infty} \alpha_k = \alpha_{\infty} > 0$, we have
	\begin{align}
		\lim_{k\to\infty}\| \gamma^{k+1} - \gamma^{k} \| =\lim_{k\to\infty}\| \omega^{k+1} - \omega^{k} \| = 0. \label{eq: two_gamma}
	\end{align}

	Next, let $\{(\gamma^{k_j}, \omega^{k_j})\}$ be a convergent subsequence of $\{(\gamma^k, \omega^k)\}$ with limit  $(\gamma^\infty, \omega^\infty)$. For any $(\gamma, \omega)\in \mathbb{R}^{|\mathcal{E}_t|}\times \mathbb{R}^{|\mathcal{E}_s|} $, it holds that
	\begin{align}
		F_{k_j}(\gamma, \omega) \geq\ & F_{k_j} (\gamma^{k_j+1}, \omega^{k_j+1}) - \langle  (\gamma^{k_j+1},\omega^{k_j+1}) - (\gamma,\omega), \delta^{k_j} \rangle  \notag\\
		\geq\ & F_{k_j} (\gamma^{k_j+1}, \omega^{k_j+1}) - \| (\gamma^{k_j+1},\omega^{k_j+1}) - (\gamma,\omega) \|  \| \delta^{k_j} \| ,\label{eq: sub_F}
	\end{align}
	where $\delta^{k_j}\in \partial F_{k_j} (\gamma^{k_j+1}, \omega^{k_j+1})$.
	The definition of $F_k$ in \eqref{def:Fk} indicates that
	\begin{align*}
		\lim_{j\to \infty} F_{k_j}(\gamma, \omega) =&\ \tilde{f}(\gamma,\omega) - \psi(\gamma^{\infty}) -  \phi(\omega^{\infty}) - \langle \gamma - \gamma^{\infty},\nabla \psi(\gamma^{\infty})\rangle  \\
		& - \langle \omega-\omega^{\infty},\nabla \phi(\omega^{\infty})\rangle + \frac{\alpha_{\infty}}{2}\|\gamma-\gamma^{\infty}\|^2 + \frac{\alpha_{\infty}}{2}\|\omega-\omega^{\infty}\|^2.
	\end{align*}
	Moreover, \eqref{eq: two_gamma} implies that  $\lim\limits_{j\rightarrow \infty}(\gamma^{k_j+1}, \omega^{k_j+1}) = \lim\limits_{j\rightarrow \infty}(\gamma^{k_j}, \omega^{k_j})=   (\gamma^\infty, \omega^\infty)$, and thus
	$\lim\limits_{j\to \infty} F_{k_j} (\gamma^{k_j+1}, \omega^{k_j+1})= \tilde{f}(\gamma^{\infty},\omega^{\infty}) - \psi(\gamma^{\infty}) -  \phi(\omega^{\infty}).
	$
	Thus, letting $j\to \infty$ in \eqref{eq: sub_F} leads to
	\begin{align*}
		& \tilde{f}(\gamma,\omega) + \frac{\alpha_{\infty}}{2}\|\gamma-\gamma^{\infty}\|^2 + \frac{\alpha_{\infty}}{2}\|\omega-\omega^{\infty}\|^2 \\
		\geq\ & \tilde{f}(\gamma^{\infty},\omega^{\infty}) + \langle \gamma - \gamma^{\infty},\nabla \psi(\gamma^{\infty})\rangle + \langle \omega-\omega^{\infty},\nabla \phi(\omega^{\infty}) \rangle,
	\end{align*}
	which is equivalent to the  conditions
	\[
	{0}_{|\mathcal{E}_t|} \in \partial_\gamma \tilde{f}(\gamma^\infty,\omega^\infty) - \nabla\psi(\gamma^\infty),
	\qquad
	{0}_{|\mathcal{E}_s|}  \in \partial_\omega \tilde{f}(\gamma^\infty,\omega^\infty) - \nabla\phi(\omega^\infty).
	\]
	Therefore, every accumulation point $(\gamma^\infty,\omega^\infty)$ of the sequence $\{(\gamma^k,\omega^k)\}$ is a critical point of problem~\eqref{pr:DC-KS-nonconvex}. This completes the proof. \qed
\end{proof}

\section{A primal-dual approach for ipDCA subproblems}
\label{sec:admm}
In this section, we focus on the efficient implementation of the proposed ipDCA framework, specifically addressing the solution of each subproblem. As established in Theorem~\ref{thm:ipDCA_convergence}, the convergence of the algorithm relies on finding an approximate solution to the subproblem \eqref{pr:inexact-proximal-DCA} that satisfies the specific inexactness condition \eqref{eq:inexactness_condition}.

However, direct minimization of the subproblem is computationally challenging due to the composite structure involving linear mappings, the KS operation, and a coupled log-determinant term. A natural approach is to employ a PG method, which has been used for convex KS-Laplacian learning in \cite{shi2024learning}. By exploiting the spectral structure of the KS matrix, the required gradients can be evaluated at a cost of $\mathcal{O}(t^3+s^3)$ per iteration, without explicitly forming or inverting the full KS matrix. Nevertheless, the gradient of the log-determinant term is not globally Lipschitz continuous on the feasible set, and thus standard PG convergence results may not directly apply. This also complicates stepsize selection in PG, where a fixed stepsize may be overly conservative, while a line search strategy incurs additional computational costs.

Motivated by these considerations, we adopt an ADMM that not only solves the
subproblem efficiently but also provides a computable certificate for verifying
the inexactness condition~\eqref{eq:inexactness_condition}.

\subsection{An alternating direction method of multipliers}
To decouple the complex structures in the objective function, we introduce auxiliary variables and reformulate the ipDCA subproblem~\eqref{pr:inexact-proximal-DCA} (up to an additive constant) as the following constrained optimization problem:
	\begin{align}\label{pr:prox-DC}
		\min_{\substack{\gamma,Z_1,v_1\\\omega,Z_2, v_2}}
		& \begin{aligned}[t]
			& -\log\det(Z_2\oplus Z_1+J_{ts})
			+ \langle v_1,c_1\rangle + \langle v_2,c_2\rangle \\
			&\quad + \frac{\alpha_k}{2}\|v_1-\gamma^k\|^2
			+ \frac{\alpha_k}{2}\|v_2-\omega^k\|^2
			+ \delta_+(\gamma) + \delta_+(\omega)
		\end{aligned} \nonumber\\
		{\rm s.t.} \quad
		& Z_1 - \mathcal{A}^*_t v_1  = {0}_{t\times t},
		\qquad \gamma - v_1 = {0}_{|\mathcal{E}_t|}, \nonumber\\
		&  Z_2 - \mathcal{A}^*_s v_2  = {0}_{s\times s},
		\qquad \omega - v_2 = {0}_{|\mathcal{E}_s|}, \\
		&  \gamma,v_1 \in \mathbb{R}^{|\mathcal{E}_t|},
		\qquad \omega,v_2 \in \mathbb{R}^{|\mathcal{E}_s|},
		\qquad    Z_1 \in \mathbb{S}^t,   \qquad Z_2\in \mathbb{S}^s. \nonumber
	\end{align}
Here, the constant vectors $c_1$ and $c_2$ are defined as
\begin{align}
	c_1 = \mathcal{A}_t R + 2 s \lambda {1}_{|\mathcal{E}_t|} - \nabla \psi({\gamma^k}),\qquad c_2 = \mathcal{A}_s W + 2 t \lambda {1}_{|\mathcal{E}_s|} - \nabla \phi({ \omega^k}). \label{def_c}
\end{align}	
Given $\sigma>0$, the augmented Lagrangian function associated with \eqref{pr:prox-DC} is \begin{align*}
	&\ \mathcal{L}_{k,\sigma} (\gamma, \omega, Z_1, Z_2, v_1, v_2; Y_1, Y_2, x_1, x_2)  \notag \\
	= &\ -\log\det(Z_2\oplus Z_1+J_{ts})
	+ \langle v_1, c_1 \rangle + \langle v_2, c_2 \rangle  \\
 & + \frac{\alpha_k}{2}\|v_1 - {\gamma^k}\|^2 + \frac{\alpha_k}{2}\|v_2 - {\omega^k}\|^2 + \delta_{+}(\gamma)+ \delta_{+}(\omega)
	\\
	& + \frac{\sigma}{2} \|Z_1 - \mathcal{A}^*_t v_1   - \sigma^{-1} Y_1 \|^2
	+ \frac{\sigma}{2} \| \gamma-v_1  - \sigma^{-1} x_1 \|^2
	- \frac{1}{2\sigma} \|Y_1\|^2 - \frac{1}{2\sigma} \|x_1\|^2 \\
	& + \frac{\sigma}{2} \| Z_2 - \mathcal{A}^*_s v_2  - \sigma^{-1} Y_2 \|^2
	+ \frac{\sigma}{2} \|  \omega -v_2- \sigma^{-1} x_2 \|^2
	- \frac{1}{2\sigma} \|Y_2\|^2 - \frac{1}{2\sigma} \|x_2\|^2.
\end{align*}

The resulting formulation naturally partitions the primal variables into two blocks, $(\gamma,\omega, Z_1, Z_2)$ and $(v_1, v_2)$. The main steps of ADMM  are summarized in Algorithm~\ref{alg:ALM}, with detailed updates  provided in Section~\ref{sect:ALM_primal_update}. The following convergence result in Theorem~\ref{thm:alm_convergence} follows from \cite[Theorem 4.1]{chen2017note}.

\begin{algorithm}[htbp]
	\caption{ADMM for ipDCA subproblem \eqref{pr:inexact-proximal-DCA}}
	\label{alg:ALM}
	\begin{algorithmic}[1]
		\REQUIRE Current iterate $({\gamma^k, \omega^k})$ of ipDCA and parameter {$\alpha_k$} from Algorithm~\ref{alg:ipDCA}.
		\INITIALIZATION
        Set $\gamma^{k,0}=v_1^{k,0}=\gamma^k$,
$\omega^{k,0}=v_2^{k,0}=\omega^k$,
$Z_1^{k,0}=\mathcal A_t^*\gamma^k$,
$Z_2^{k,0}=\mathcal A_s^*\omega^k$, and
$(Y_1^{k,0},Y_2^{k,0},x_1^{k,0},x_2^{k,0})
=(0,0,0,0)$.
        Choose $\sigma>0$ and $\tau\in(0,\frac{1+\sqrt{5}}{2})$. Set $l\gets0$. Compute $c_1$ and $c_2$ via \eqref{def_c}.
        \WHILE{the stopping criterion
        \eqref{eq:inexactness_condition} is not satisfied with
        $(\gamma^{k+1},\omega^{k+1})=
        (\gamma^{k,l},\omega^{k,l})$}
        \label{step:admm_stop}
        \STATE
        \label{step:admm_primal}
        Compute
        \begin{align}
		&{(v_1^{k,l+1}, v_2^{k,l+1})} \notag\\  &\qquad \qquad =\underset{ v_1, v_2}{\arg\min} \ \ \mathcal{L}_{ k,\sigma} ({\gamma^{k,l}, \omega^{k,l}, Z_1^{k,l}, Z_2^{k,l}, v_1, v_2}; Y_1^{k,l}, Y_2^{k,l}, x_1^{k,l}, x_2^{k,l}), \label{eq:alm_block_1} \\
		&{ (\gamma^{k,l+1}, \omega^{k,l+1}, Z_1^{k,l+1},  Z_2^{k,l+1})}\notag\\         &\qquad \qquad =\underset{ \gamma, \omega,  Z_1, Z_2}{\arg\min}  \ \mathcal{L}_{ k,\sigma} ({\gamma, \omega, Z_1, Z_2, v_1^{k,l+1}, v_2^{k,l+1}}; Y_1^{k,l}, Y_2^{k,l}, x_1^{k,l}, x_2^{k,l}) . \label{eq:alm_block_2}
		\end{align}
		\STATE Update the multipliers
		$(Y_1^{k,l+1}, Y_2^{k,l+1}, x_1^{k,l+1}, x_2^{k,l+1})$ as
		$$\begin{aligned}
			Y_1^{k,l+1} = Y_1^{k,l} - {\tau\sigma} (Z_1^{k,l+1} - \mathcal{A}^*_t v_1^{k,l+1} ),\qquad x_1^{k,l+1} = x_1^{k,l} - {\tau\sigma} (\gamma^{k,l+1} - v_1^{k,l+1}),\\
			Y_2^{k,l+1} = Y_2^{k,l} - {\tau\sigma} (Z_2^{k,l+1} - \mathcal{A}^*_s v_2^{k,l+1} ),\qquad x_2^{k,l+1} = x_2^{k,l} - {\tau\sigma} (\omega^{k,l+1} - v_2^{k,l+1}).
		\end{aligned}$$
        \STATE Set 
        $l\gets l+1$.
        \ENDWHILE
		\ENSURE{Approximate solution $(\gamma^{k+1}, \omega^{k+1})$ to problem \eqref{pr:inexact-proximal-DCA}.
		}
	\end{algorithmic}
\end{algorithm}	

\begin{theorem} \label{thm:alm_convergence}
    Suppose that the stopping criterion \eqref{eq:inexactness_condition} in line~\ref{step:admm_stop} is omitted, so that Algorithm~\ref{alg:ALM} generates an infinite sequence. Then the generated sequence  $\{(\gamma^{k,l}, \omega^{k,l}, Z_1^{k,l}, Z_2^{k,l}, v_1^{k,l}, v_2^{k,l})\}$  converges to the optimal solution of problem~\eqref{pr:prox-DC}, and $\{(Y_1^{k,l}, Y_2^{k,l}, x_1^{k,l}, x_2^{k,l})\}$ converges to an optimal solution of its dual.
\end{theorem}

\subsection{Computable inexactness certificates}
We now address the practical verification of the inexactness condition \eqref{eq:inexactness_condition} based on KKT residuals. Direct verification is nontrivial, as it requires evaluating the distance to the subdifferential of a complex composite function.

Let $\mathcal{A}=\operatorname{Diag}(\mathcal{A}_t,\mathcal{A}_s)$ and define the convex function $f:\mathbb S^t\times\mathbb S^s\to(-\infty,+\infty]$ by
\begin{equation}\label{def-ell}
 f(X,Y)\coloneqq
 \begin{cases}
 -\log\det(Y\oplus X+J_{ts}), & \text{if }Y\oplus X+J_{ts}\succ0,\\
 +\infty, & \text{otherwise}.
 \end{cases}
\end{equation}

\begin{proposition}\label{prop:checkable_inexactness}
	At iteration $l\geq 1$ of Algorithm~\ref{alg:ALM}, let $\underline{\lambda}=\lambda_{\min}(Z_2^{k,l}\oplus Z_1^{k,l}+J_{ts})/\sqrt{2}$.
	We define three KKT residuals of problem \eqref{pr:prox-DC} as
	\begin{align}
		h &\coloneqq \bigl(\alpha_k(v_1^{k,l}-\gamma^k)+\mathcal A_t Y_1^{k,l}+x_1^{k,l}+c_1,
		\alpha_k(v_2^{k,l}-\omega^k)+\mathcal A_s Y_2^{k,l}+x_2^{k,l}+c_2\bigr), \notag\\
		U &\coloneqq (Z_1^{k,l}-\mathcal A_t^*v_1^{k,l},Z_2^{k,l}-\mathcal A_s^*v_2^{k,l}), \label{eq: error_term}\\
		u &\coloneqq (\gamma^{k,l}-v_1^{k,l},\omega^{k,l}-v_2^{k,l}). \notag
	\end{align}
	Let $\epsilon=\|U-\mathcal A^*u\|$ and
	$r=h+\alpha_k u+(\tau-1)\sigma(\mathcal A U+u)$.
	If $\epsilon<\underline{\lambda}$, then
	\begin{equation}\label{eq:checkable_DCA_cond_2}
		\operatorname{dist}(0,\partial F_k(\gamma^{k,l},\omega^{k,l}))
		\leq R\coloneqq\|r\|+\frac{\epsilon(t+s)}{\underline{\lambda}^2-\underline{\lambda}\epsilon}\sqrt{\max\{|\mathcal E_t|,|\mathcal E_s|\}}.
	\end{equation}
	In particular, if
	\[
		\epsilon<\underline{\lambda},\qquad
		R\leq\frac{\alpha_k}{4}\|(\gamma^{k,l},\omega^{k,l})-(\gamma^k,\omega^k)\|,
	\]
	the point $(\gamma^{k+1},\omega^{k+1})=(\gamma^{k,l},\omega^{k,l})$ satisfies the inexactness condition \eqref{eq:inexactness_condition}.
\end{proposition}

\begin{proof}
	To prove the desired result, it suffices to show that when $\epsilon<\underline{\lambda}$, there exists
	$\delta\in\partial F_k(\gamma^{k,l},\omega^{k,l})$ such that $\|\delta\|\leq R$.
	Recall from \eqref{def:Fk} and \eqref{def_c} that for $(\gamma,\omega)\in\operatorname{dom}F_k$,
	\[
		\partial F_k(\gamma,\omega)=\mathcal A\nabla f(\mathcal A_t^*\gamma,\mathcal A_s^*\omega)
		+\partial\delta_+(\gamma,\omega)+\alpha_k(\gamma-\gamma^k,\omega-\omega^k)+(c_1,c_2).
	\]

	First, we construct a vector $\delta\in\partial F_k(\gamma^{k,l},\omega^{k,l})$.
	From the last two equations in \eqref{eq: error_term}, we have
	\[
		\epsilon=\|U-\mathcal A^*u\|
		=\|(Z_1^{k,l},Z_2^{k,l})-(\mathcal A_t^*\gamma^{k,l},\mathcal A_s^*\omega^{k,l})\|.
	\]
	Since $\epsilon<\underline{\lambda}$, Lemma~\ref{lemma: gradients}(ii) implies that
	$(\mathcal A_t^*\gamma^{k,l},\mathcal A_s^*\omega^{k,l})\in\operatorname{dom}f$.
	From the optimality conditions of \eqref{eq:alm_block_2} and the multiplier updates, we have
	\begin{align*}
		(x_1^{k,l},x_2^{k,l})+(\tau-1)\sigma u
		&\in\partial\delta_+(\gamma^{k,l},\omega^{k,l}),\\
		(Y_1^{k,l},Y_2^{k,l})+(\tau-1)\sigma U
		&=\nabla f(Z_1^{k,l},Z_2^{k,l}).
	\end{align*}
	Substituting the second relation into the first equation in \eqref{eq: error_term} and using the definitions of $u$ and $r$ yields
	\begin{align*}
		&(x_1^{k,l},x_2^{k,l})+(\tau-1)\sigma u\\
		&=r-\alpha_k u-\mathcal A\nabla f(Z_1^{k,l},Z_2^{k,l})
		-\alpha_k(v_1^{k,l}-\gamma^k,v_2^{k,l}-\omega^k)-(c_1,c_2)\\
		&=r-\mathcal A\nabla f(Z_1^{k,l},Z_2^{k,l})
		-\alpha_k(\gamma^{k,l}-\gamma^k,\omega^{k,l}-\omega^k)-(c_1,c_2).
	\end{align*}
	By substituting the above expression and the inclusion into the formula for $\partial F_k$,
	we obtain a valid subgradient $\delta\in\partial F_k(\gamma^{k,l},\omega^{k,l})$ defined by
	\begin{equation*}
		\delta\coloneqq r-\mathcal A\nabla f(Z_1^{k,l},Z_2^{k,l})
		+\mathcal A\nabla f(\mathcal A_t^*\gamma^{k,l},\mathcal A_s^*\omega^{k,l}).
	\end{equation*}

	Next, we bound the term $\|\delta\|$. The triangle inequality gives
	\begin{align*}
		\|\delta\|&\leq\|r\|+\|\mathcal A\nabla f(Z_1^{k,l},Z_2^{k,l})
		-\mathcal A\nabla f(\mathcal A_t^*\gamma^{k,l},\mathcal A_s^*\omega^{k,l})\|\\
		&\leq\|r\|+\|\mathcal A\|_2
		\|\nabla f(Z_1^{k,l},Z_2^{k,l})-\nabla f(\mathcal A_t^*\gamma^{k,l},\mathcal A_s^*\omega^{k,l})\|\\
		&\leq\|r\|+\frac{\epsilon(t+s)}{\underline{\lambda}^2-\underline{\lambda}\epsilon}\sqrt{\max\{|\mathcal E_t|,|\mathcal E_s|\}}{}=R,
	\end{align*}
	where the last inequality follows from the bound on $\|\mathcal A\|_2$ in Lemma~\ref{lemma:operator}(ii) and the property of $\nabla f$ in Lemma~\ref{lemma: gradients}(ii). This proves \eqref{eq:checkable_DCA_cond_2}. Combining this with
	$R\leq\frac{\alpha_k}{4}\|(\gamma^{k,l},\omega^{k,l})-(\gamma^k,\omega^k)\|$ yields \eqref{eq:inexactness_condition}.
    \qed
\end{proof}

As will be shown in Section \ref{sect:ALM_primal_update}, \(\underline{\lambda}\) can be computed solely from the eigenvalues of \(Z_1^{k,l}\) and \(Z_2^{k,l}\), without forming the full \(ts\times ts\) matrix.

\subsection{Implementation details}\label{sect:ALM_primal_update}
This section details the efficient implementation of the primal update (Line~\ref{step:admm_primal} in Algorithm~\ref{alg:ALM}) and analyzes the overall computational complexity.

Problem~\eqref{eq:alm_block_1} for the first block is separable in $v_1$ and $v_2$, and thus the updates can be computed independently. The update for $v_1$ is
\begin{align*}
	\min_{v_1}
	\langle v_1, c_1 \rangle \!+\! \frac{ \alpha_k}{2}\|v_1 \!-\!  \gamma^k\|^2 \!+\! \frac{\sigma}{2} \|Z_1^{k,l} \!-\! \mathcal{A}^*_t v_1  \!-\! \sigma^{-1} Y_1^{k,l} \|^2 \!+\! \frac{\sigma}{2} \| \gamma^{k,l} \!-\! v_1  \!-\! \sigma^{-1} x_1^{k,l} \|^2,
\end{align*}
the optimality condition of which leads to the linear system
\begin{align*}
	\big[(\alpha_k \!+\! \sigma) I_{|\mathcal{E}_t|} \!+\!  \sigma \mathcal{A}_t \mathcal{A}^*_t \big] v_1 =      \alpha_k\gamma^k \!+\!  \sigma \mathcal{A}_t ( Z_1^{k,l}  \!-\! \sigma^{-1} Y_1^{k,l} ) \!+\! \sigma \gamma^{k,l} \!-\! x_1^{k,l} \!-\! c_1.
\end{align*}
Since the number of nodes $t$ is typically much smaller than the number of edges $|\mathcal{E}_t|$, we can invert the coefficient matrix efficiently using the Sherman–Morrison–Woodbury formula. It follows from  Lemma~\ref{lemma:operator} that $\mathcal{A}_t\mathcal{A}_t^{*} =2I_{|\mathcal{E}_t|} + |B_t|^\top |B_t|$, where $|B_t|\in\mathbb{R}^{t\times|\mathcal{E}_t|}$ denotes the element-wise absolute value of the incidence matrix. Let $|B_t| = U \operatorname{Diag}(\varrho) V^\top$ be its thin singular value decomposition (SVD). Then
\begin{align*}
	& \big[(\alpha_k + \sigma )I_{|\mathcal{E}_t|} + \sigma \mathcal{A}_t \mathcal{A}_t^{*} \big]^{-1}  =\big[(\alpha_k + 3 \sigma)I_{|\mathcal{E}_t|} +\sigma |B_t|^\top |B_t|\big]^{-1} \\
	=\ & (\alpha_k \!+\! 3\sigma )^{-1} I_{|\mathcal{E}_t|} \!-\!\sigma (\alpha_k \!+\! 3\sigma)^{-2}  |B_t|^\top \big[I_t \!+\! \sigma(\alpha_k \!+\! 3 \sigma)^{-1}  |B_t||B_t|^\top \big]^{-1} |B_t|  \\
	=\ & (\alpha_k + 3 \sigma)^{-1}I_{|\mathcal{E}_t|} - \sigma (\alpha_k + 3\sigma)^{-2} V \operatorname{Diag}\left(\varsigma \right)V^\top,
\end{align*}
where $\varsigma$ has the same dimension as $\varrho$ and is defined componentwise as $\varsigma_i = \varrho_i^{2}/(1+\varrho_i^{2}\sigma(\alpha_k + 3\sigma)^{-1})$. The update for $v_2$ follows analogously, with $|B_t|$ replaced by $|B_s|$ and the corresponding quantities appropriately substituted.

For the second block, problem~\eqref{eq:alm_block_2} decomposes into three independent subproblems in $\gamma$, $\omega$, and $(Z_1,Z_2)$, respectively.
The update for $\gamma$ is a projection onto the nonnegative orthant:
\begin{align*}
	&\underset{\gamma}{\arg\min}  \left\{ \frac{\sigma}{2} \|  \gamma -{ v_1^{k,l+1}} - \sigma^{-1} x_1^{k,l} \|^2 + \delta_{+}(\gamma) \right\} = \Pi_+(v_1^{k,l+1}+\sigma^{-1}x_1^{k,l}).
\end{align*}
Similarly, the update for \(\omega\) is given by \(\Pi_+ ({ v_2^{k,l+1}}+\sigma^{-1} x_2^{k,l})\).

The update for $(Z_1,Z_2)$ presents the most significant computational challenge among the block updates. It involves the proximal operator of the convex function $f$. It is given by
\eqref{eq: def_joint_prox} in Proposition~\ref{prop: prox_op_ell} with
$\beta=1/\sigma$ and
\[
 M=\mathcal A_t^*v_1^{k,l+1}+\sigma^{-1}Y_1^{k,l},\qquad
 N=\mathcal A_s^*v_2^{k,l+1}+\sigma^{-1}Y_2^{k,l}.
\]
The spectral approach of \cite{lin2024dnnlasso} exploits full orthogonal invariance. Here, $J_{ts}$ singles out the direction ${1}_s\otimes{1}_t$. We show that the joint proximal problem still reduces to $t+s$ eigenvalues when each proximal center $M$ and $N$ has constant row sums. The proof is given in Appendix~\ref{pf:prop_prox_op_ell}.
\begin{proposition}\label{prop: prox_op_ell}
Let $\beta>0$ and let $M\in\mathbb S^t$ and $N\in\mathbb S^s$ have constant row sums. Choose eigendecompositions
\begin{equation}\label{prox_center_eigendecom}
\begin{aligned}
 M&=U\operatorname{Diag}(\xi)U^\top, & U_{:,1}&={1}_t/\sqrt t,\\
 N&=V\operatorname{Diag}(\eta)V^\top, & V_{:,1}&={1}_s/\sqrt s.
\end{aligned}
\end{equation}
Then the problem
\begin{equation}\label{eq: def_joint_prox}
 \min_{X\in\mathbb S^t,\,Y\in\mathbb S^s}
 \beta f(X,Y)+\frac12\|X-M\|^2+\frac12\|Y-N\|^2
\end{equation}
has the unique solution
\[
 X^*=U\operatorname{Diag}(\vartheta)U^\top,\qquad
 Y^*=V\operatorname{Diag}(\zeta)V^\top,
\]
where $(\vartheta,\zeta)\in\mathbb R^t\times\mathbb R^s$ uniquely solves
\begin{equation}\label{eq:joint-prox-eigenvalues}
\begin{aligned}
 \frac{\vartheta_i-\xi_i}{\beta}
 &=\sum_{j=1}^s\frac{1}{d_{ij}}, &&i=1,\ldots,t,\\
 \frac{\zeta_j-\eta_j}{\beta}
 &=\sum_{i=1}^t\frac{1}{d_{ij}}, &&j=1,\ldots,s,
\end{aligned}
\end{equation}
subject to $d_{ij}>0$ for all $i,j$. Here $d_{11}=\vartheta_1+\zeta_1+1$ and $d_{ij}=\vartheta_i+\zeta_j$ for $(i,j)\ne(1,1)$.
\end{proposition}

In Algorithm~\ref{alg:ALM}, $M$ and $N$ initially have zero row sums since
$(Y_1^{k,0},Y_2^{k,0})=(0,0)$ and $\mathcal A_t^*v_1$ and $\mathcal A_s^*v_2$
have zero row sums for all $v_1,v_2$. Whenever $M$ and $N$ have constant row sums, Proposition~\ref{prop: prox_op_ell} implies that the updated $Z_1$ and $Z_2$ do as well.
The multiplier updates preserve this property, so $M$ and $N$ have constant row sums at every iteration by induction.

We briefly analyze the computational cost of Algorithm~\ref{alg:ALM}. The dominant cost per primal update typically arises from two eigen-decompositions and the corresponding matrix reconstructions in the joint update of $(Z_1^{k,l+1},Z_2^{k,l+1})$, requiring $\mathcal{O}(t^3+s^3)$ operations. The updates of $v_1$ and $v_2$ using precomputed SVDs of $|B_t|$ and $|B_s|$ require \(O(t|\mathcal E_t|+s|\mathcal E_s|)\) operations, which is at most \(O(t^3+s^3)\). All remaining operations, including the projections onto the nonnegative orthant and the solution of \eqref{eq:joint-prox-eigenvalues}, are typically less computationally demanding. By Proposition~\ref{prop:checkable_inexactness} and Lemma~\ref{lemma: gradients}, the ADMM stopping criterion \eqref{eq:inexactness_condition} can be checked by reusing the eigenvalue decompositions computed in the primal update, thereby incurring negligible additional computational cost.

\section{Numerical experiments}
\label{sec:numerical}
First, in Section~\ref{sec:alg_comparasion}, we compare the running times of ADMM (Algorithm~\ref{alg:ALM}) and two existing methods for solving KS-L1 (i.e., \eqref{eq:KS-nonconvex0} with $p(\Theta)=\lambda\|\Theta\|_{1,\mathrm{off}}$). We focus on KS-L1 because few existing solvers directly address KS-MCP, and each ipDCA subproblem for KS-MCP is essentially KS-L1.

Second, we compare different models in terms of graph recovery, estimation accuracy, and interpretability. On synthetic data (Section~\ref{sec:model_synthetic}), we compare KS-MCP, KS-L1, G-MCP, and G-L1, where the latter two are Gaussian Laplacian models with MCP and $\ell_1$ regularization, respectively. On real data (Section~\ref{sec:real}), we focus on the
comparison between KS-MCP and KS-L1.

All numerical experiments were conducted in MATLAB R2026a on a workstation running 64-bit Windows 11 Pro equipped with an Intel Core Ultra 9 285K processor (3.70 GHz) and 128 GB of RAM.

\subsection{Time comparison for solving KS-L1}\label{sec:alg_comparasion}
The DC problem~\eqref{pr:DC-KS-nonconvex} reduces to KS-L1 when
$\psi\equiv\phi\equiv0$. We compare the following three methods for solving KS-L1.
\begin{itemize}[dashlist]
    \item \textbf{ADMM}.
    We set $\alpha_k=0$ and $\psi\equiv\phi\equiv0$ in \eqref{def:Fk}
    and then implement Algorithm~\ref{alg:ALM}, with \eqref{eq:inexactness_condition} replaced by \eqref{eq:KS-L1-KKT}.

    \item \textbf{MWGL}~\cite{shi2024learning} (PG method  with the default fixed step size of $10^{-3}$). MWGL is used only in the no-prior setting as the original MATLAB code does not support prescribed edge sets.

    \item \textbf{PGD-LS} (PG method with backtracking line search).
    We translate the R code of~\cite{ying2020nonconvex} into MATLAB and adapt it to the KS setting by jointly updating the row and column edge weights.
\end{itemize}
We use the same KKT stopping criterion
\begin{equation}\label{eq:KS-L1-KKT}
\left\|(\gamma,\omega)-\Pi_+\bigl((\gamma,\omega)-\nabla f_0(\gamma,\omega)\bigr)\right\|
\leq 10^{-6},
\end{equation}
where $f_0$ is obtained from $\tilde f$ in \eqref{pr:DC-KS-nonconvex} by omitting $\delta_+(\gamma)$ and $\delta_+(\omega)$. We set $\lambda=10^{-5}$ and initialize  candidate edge weights to be $0.2$.

We generate synthetic data as follows. For the true row Laplacian $\Gamma_0\in\mathbb{S}^{t}_+$, we generate an Erd\H os-R\'enyi graph $\mathcal{G}_{\text{ER}}^{(t,0.3)}$, in which each edge is included independently with probability $0.3$ and its weight is drawn uniformly from $[0.1,3]$. The true column Laplacian $\Omega_0$ is constructed analogously using  $\mathcal{G}_{\text{ER}}^{(s,0.3)}$. The generated factor graphs are required to be connected. The corresponding true adjacency matrices are obtained directly from these graphs. Then we sample observations $\{Z^{(k)}\}_{k=1}^n$ such that each vector ${\rm vec}(Z^{(k)})$ is drawn independently as ${\rm vec}(Z^{(k)}) \sim \mathcal{N}({0}_{ts},(\Omega_0\oplus\Gamma_0)^{\dagger})$.
We consider two levels of prior knowledge on the underlying Laplacians: no prior information and partial prior information. In the no-prior setting, we assume fully connected row and column adjacency graphs. In the partial-prior setting, we construct the row and column adjacency graphs by augmenting the true adjacencies with an equal number of randomly selected non-edge pairs.

\begin{figure}[!t]
	\centering
	\includegraphics[width=0.75\linewidth]{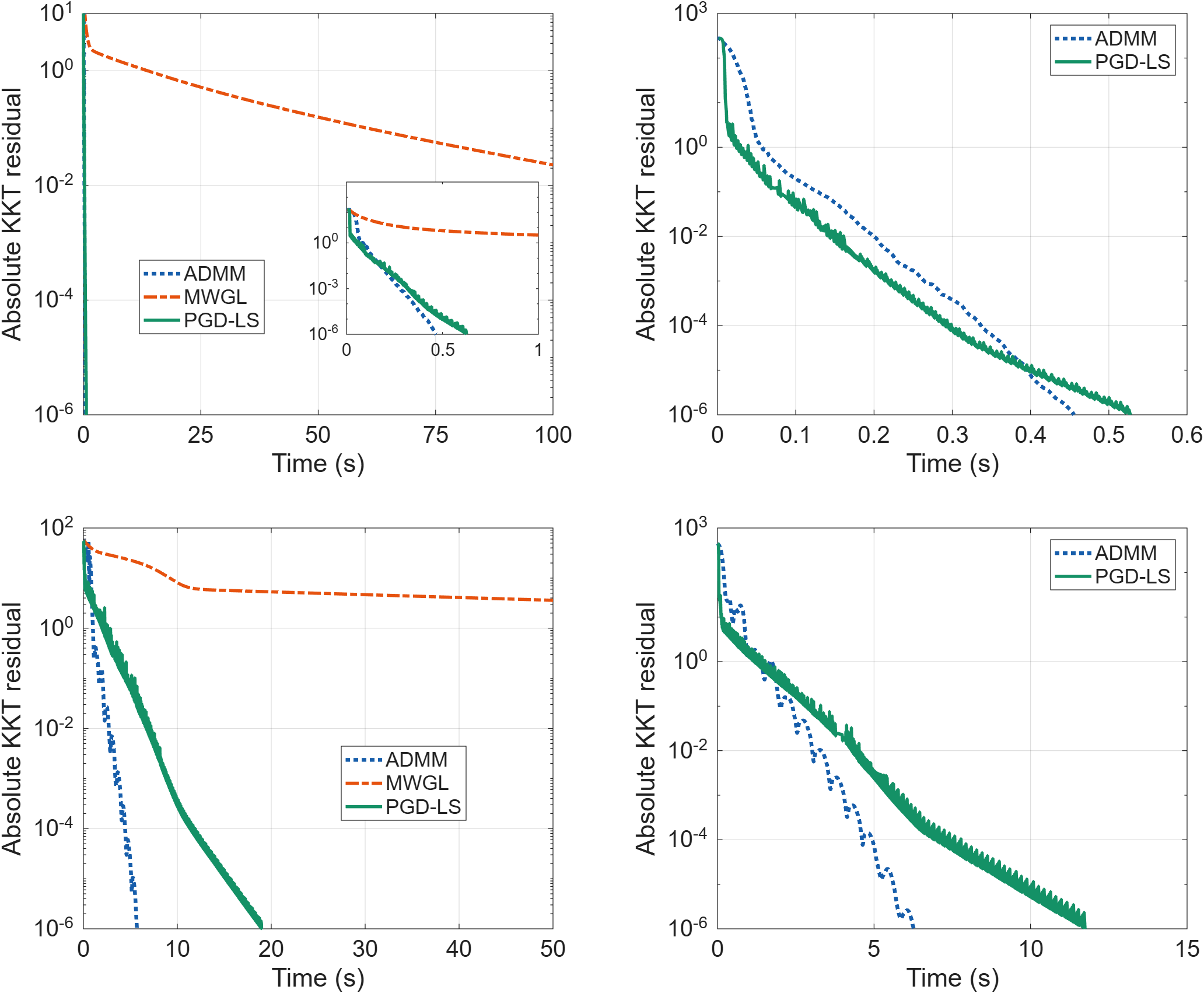}
    \caption{
    Absolute KKT residual in \eqref{eq:KS-L1-KKT}  against running time in seconds for solving KS-L1 on synthetic data in the no-prior (left) and partial-prior (right) settings, with $(t,s)=(50,70)$ (top) and $(150,200)$ (bottom).
    }
	\label{fig:alg_syn}
\end{figure}

Figure~\ref{fig:alg_syn} compares three methods for solving KS-L1 on synthetic data
with $(t,s)\in\{(50,70),(150,200)\}$, $n=100ts$. For all instances, ADMM reaches a KKT residual of $10^{-6}$  within $7$ seconds. For $(t,s)=(50,70)$, PGD-LS and ADMM exhibit comparable performance. For $(t,s)=(150,200)$, ADMM outperforms PGD-LS in both settings, with PGD-LS requiring 19.0 seconds (no-prior) and 11.7 seconds (partial-prior) to reach the target accuracy.
In the no-prior setting, the KKT residual for MWGL remains well above the target, at $2.3\times10^{-2}$ after 100 seconds for $(t,s)=(50,70)$ and $3.6$ after 50 seconds for $(t,s)=(150,200)$.

\begin{figure}[H]
	\centering
\includegraphics[width=0.8\linewidth]{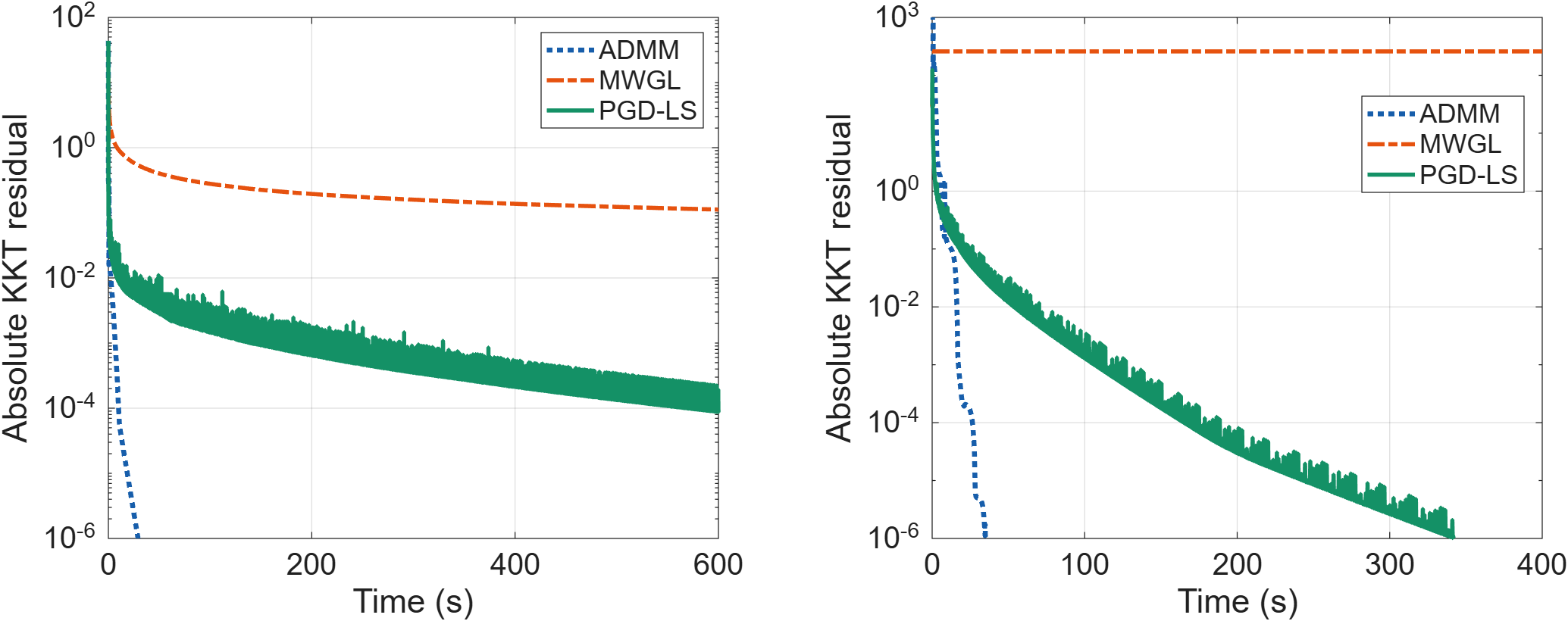}
	\caption{
    Absolute KKT residual in \eqref{eq:KS-L1-KKT}  against running time in seconds for solving KS-L1 on  DJIA (left) and SST (right) data.}
	\label{fig:alg_real}
\end{figure}

We now extend the comparison from synthetic data to real DJIA and SST data,  with
$(t,s,n)=(31,5,3018)$ and $(4,220,79)$, respectively. The data description is deferred to Section~\ref{sec:real}. As shown in Figure~\ref{fig:alg_real}, ADMM reaches an absolute
KKT residual of $10^{-6}$ in 29.2 seconds on DJIA and 35.0 seconds on SST. On DJIA, the residuals of PGD-LS and MWGL remain at $8.5\times10^{-5}$ and $10^{-1}$, respectively, after 600 seconds. On SST, PGD-LS reaches the same accuracy in 341.6 seconds, while MWGL shows little progress.

\subsection{Model comparison on synthetic data}\label{sec:model_synthetic}
We compare the graph recovery and estimation accuracy of four models, G-L1, G-MCP, KS-L1, and KS-MCP, on synthetic data.

\subsubsection{Setup}\label{sec:setup}
{G-L1 and G-MCP are Gaussian Laplacian models of the form}
\begin{equation}\label{eq:G-model}
    \min_{\Theta\in\mathcal{L}^{ts}(A_{ts})}
    -\log\det(\Theta+J_{ts})+\langle S,\Theta\rangle+p(\Theta),
\end{equation}
where $A_{ts}$ specifies the candidate edges of the joint graph
and $p$ penalizes the off-diagonal entries of $\Theta$.
\begin{itemize}[dashlist]

    \item \textbf{KS-L1}. As in Section~\ref{sec:alg_comparasion}, we use ADMM (Algorithm~\ref{alg:ALM}) to solve it. Here, we stop when the relative KKT residual falls below $10^{-6}$.

    \item \textbf{KS-MCP}. We adopt the MCP penalty defined by~\eqref{eq: p_formula}--\eqref{fct-MCP} and fix its concavity parameter to $\nu=1.5$ as suggested by~\cite{zhang2010nearly}.
    We employ the proposed ipDCA (Algorithm~\ref{alg:ipDCA})
    to solve the equivalent form \eqref{eq:KS-nonconvex}, terminating the iterations once
    {\small
    \[
    \max\left\{
    \frac{\|\gamma^k-\gamma^{k-1}\|}{1+\|\gamma^{k-1}\|},
    \frac{\|\omega^k-\omega^{k-1}\|}{1+\|\omega^{k-1}\|}
    \right\}<10^{-6}
    \enspace\text{or}\enspace
    \frac{|F(\gamma^k,\omega^k)-F(\gamma^{k-1},\omega^{k-1})|}
    {1+|F(\gamma^{k-1},\omega^{k-1})|}<10^{-6},
    \]}
    where the objective function $F$ is defined in \eqref{pr:DC-KS-nonconvex}.
    
    \item \textbf{G-L1}. We solve \eqref{eq:G-model} with $p(\Theta)=\lambda\|\Theta\|_{1,\operatorname{off}}$ using the ADMM framework provided in~\cite{zhang2023learning}.

    \item \textbf{G-MCP}. We solve \eqref{eq:G-model} with the MCP penalty
    defined by~\eqref{eq: p_formula}--\eqref{fct-MCP} ($\nu=1.5$) using the proximal DCA of \cite{zhang2023learning}. 
\end{itemize}

We follow the synthetic data generation procedure described in Section~\ref{sec:alg_comparasion}. In the no-prior setting, the Gaussian models use $A_{ts}={1}_{ts}{{1}_{ts}}^\top$ in \eqref{eq:G-model}. In the partial-prior setting, the Gaussian models use $A_{ts}=A_s\oplus A_t$ in \eqref{eq:G-model}, which implicitly encodes the KS sparsity pattern. For each dimension pair, we test four sample sizes $n \in \{100ts, 10ts, ts, 0.1ts\}$ under both no-prior and partial-prior settings. We compare all four models for $(t,s)\in\{(40,50),(50,70)\}$.
For $(t,s)\in\{(80,100),(150,200)\}$, we restrict the comparison to KS-L1 and KS-MCP due to the high computational and memory requirements of the Gaussian models. For each setting, we conduct ten replications using random seeds $20261111$--$20261120$.

We choose  $\lambda$  by minimizing the extended Bayesian information criterion (eBIC) over the grid $\{10^a \mid a=-5,-4.5,\ldots,-0.5\}$. For the KS-structured models (KS-L1 and KS-MCP), given an estimator $(\hat{\Gamma}, \hat{\Omega})$, we define
\begin{align*}
	& \operatorname{eBIC}(\hat{\Gamma},\hat{\Omega}) = \ -\log\det(\hat{\Omega}\oplus\hat{\Gamma}+J_{ts})+\langle\hat{\Gamma}, R\rangle+\langle\hat{\Omega}, W\rangle  \nonumber\\
	&\quad \quad + \left(\frac{\log(n)}{n} + \frac{\frac{1}{2}\log(\frac{1}{2}\|A_t\|_{0,\operatorname{off}}+\frac{1}{2}\|A_s\|_{0,\operatorname{off}})}{n}\right)  \frac{\|\hat{\Gamma}\|_{0,\operatorname{off}} + \|\hat{\Omega}\|_{0,\operatorname{off}} }{2},
\end{align*}
where $\|\cdot\|_{0,\mathrm{off}}$ denotes the number of nonzero off-diagonal entries, and $A_t$ and $A_s$ are the prior row and column adjacency matrices. The term $\frac{1}{2}\|A_t\|_{0,\operatorname{off}}+\frac{1}{2}\|A_s\|_{0,\operatorname{off}}$ represents the effective degrees of freedom for the KS-structured models. For the Gaussian models (G-L1 and G-MCP), which yield an estimator $\hat{\Theta}$, we use 
$$
\operatorname{eBIC}(\hat{\Theta}) \!=\! -\log \det (\hat{\Theta}+J_{ts}) + \langle\hat{\Theta}, S\rangle + \left(\frac{\log(n)}{n} + \frac{\frac{1}{2}\log(\frac{1}{2}{\|A_{ts}\|_{0,\operatorname{off}}})}{n}\right)\! \frac{\|\hat{\Theta}\|_{0,\operatorname{off}}}{2},
$$
where $\frac{1}{2}{\|A_{ts}\|_{0,\operatorname{off}}}$ is the corresponding degrees of freedom.

In each experiment, the estimation and edge-recovery performance is evaluated using the relative error and the F-score. For an estimator $\hat{\Theta}\in\mathbb{R}^{ts\times ts}$ (with $\hat{\Theta} = \hat{\Omega} \oplus \hat{\Gamma}$ for KS-structured models), we define
$$
\text{Rel. err.} = \frac{\|\hat{\Theta}-(\Omega_0\oplus\Gamma_0)\|}{\|\Omega_0\oplus\Gamma_0\|}, \quad  \text{F-score} = \frac{2\text{tp}}{2\text{tp}+\text{fp}+\text{fn}},
$$
where tp, fp, and fn denote the numbers of true positives, false positives, and false negatives, respectively. We select exactly those edges with nonzero estimated weights, without applying a numerical threshold. We limit the running time of each solver to 1800 seconds per fit.

\subsubsection{Results}
We use eBIC-selected $\lambda$ and then compare  F-score, relative error, and running time. We report the means over ten replications, with sample standard deviations in parentheses.
Running times are measured at the selected $\lambda$ and rounded up to whole seconds. An entry of $1800\,(-)$ indicates that the time limit was reached in all replications. The highest mean F-score and the lowest mean relative error are highlighted in bold.

\begin{table}[!t]
\centering
\caption{Comparison of four models with $(t,s)=(40,50)$.}\label{tab:syn_40_50}
\setlength{\tabcolsep}{1.55pt}
\renewcommand{\arraystretch}{1}
\resizebox{\linewidth}{!}{%
\begin{tabular}{@{}clrrr rrr@{}}
\toprule
\multirow{2}{*}{$n$} & \multirow{2}{*}{Model} & \multicolumn{3}{c}{No prior} & \multicolumn{3}{c}{Partial prior} \\
\cmidrule(lr){3-5}\cmidrule(lr){6-8}
 & & F-score & Rel. err. & Time (s) & F-score & Rel. err. & Time (s) \\
\midrule
\multirow{4}{*}{$100ts$} & G-L1 & .4574\,(.0035) & .0182\,(.0002) & 347\,(38) & .8407\,(.0020) & .0129\,(.0002) & 84\,(19) \\
 & G-MCP & .5960\,(.2224) & .2182\,(.3229) & 1390\,(295) & .8407\,(.0020) & .0128\,(.0002) & 700\,(158) \\
 & KS-L1 & .7358\,(.0087) & .0022\,(.0001) & 1\,(1) & .8375\,(.0034) & .0020\,(.0001) & 1\,(1) \\
 & KS-MCP & \textbf{.9997}\,(.0005) & \textbf{.0016}\,(.0001) & 1\,(1) & \textbf{.9998}\,(.0005) & \textbf{.0016}\,(.0001) & 1\,(1) \\
\addlinespace[3pt]
\multirow{4}{*}{$10ts$} & G-L1 & .4274\,(.0052) & .0565\,(.0007) & 406\,(97) & .8271\,(.0029) & .0397\,(.0006) & 95\,(22) \\
 & G-MCP & .7297\,(.2100) & .4790\,(.2969) & 1608\,(312) & .8119\,(.0494) & .0656\,(.0820) & 830\,(386) \\
 & KS-L1 & .7389\,(.0056) & .0067\,(.0001) & 1\,(1) & .8389\,(.0071) & .0059\,(.0001) & 1\,(1) \\
 & KS-MCP & \textbf{.9903}\,(.0040) & \textbf{.0056}\,(.0002) & 1\,(1) & \textbf{.9918}\,(.0038) & \textbf{.0055}\,(.0002) & 1\,(1) \\
\addlinespace[3pt]
\multirow{4}{*}{$ts$} & G-L1 & .3133\,(.0064) & .1646\,(.0016) & 526\,(135) & .7689\,(.0053) & .1170\,(.0013) & 113\,(25) \\
 & G-MCP & .4207\,(.0600) & .5357\,(.2065) & 1667\,(282) & .5918\,(.2307) & .4111\,(.3805) & 1156\,(575) \\
 & KS-L1 & .7343\,(.0152) & .0205\,(.0004) & 1\,(1) & .8369\,(.0129) & .0184\,(.0005) & 1\,(1) \\
  & KS-MCP & \textbf{.9235}\,(.0071) & \textbf{.0194}\,(.0004) & 1\,(1) & \textbf{.9491}\,(.0077) & \textbf{.0179}\,(.0005) & 1\,(1) \\
\addlinespace[3pt]
\multirow{4}{*}{$0.1ts$} & G-L1 & .0827\,(.0034) & .3769\,(.0021) & 679\,(64) & .5620\,(.0092) & .3010\,(.0028) & 148\,(33) \\
 & G-MCP & .0578\,(.0237) & .6702\,(.2530) & 1566\,(306) & .3082\,(.1322) & .6976\,(.2092) & 1529\,(539) \\
 & KS-L1 & .7131\,(.0123) & \textbf{.0627}\,(.0016) & 1\,(1) & .8155\,(.0094) & \textbf{.0569}\,(.0014) & 1\,(1) \\
 & KS-MCP & \textbf{.7753}\,(.0097) & .0629\,(.0016) & 1\,(1) & \textbf{.8537}\,(.0099) & .0572\,(.0014) & 1\,(1) \\
\bottomrule
\end{tabular}%
}
\end{table}

\begin{table}[!t]
\centering
\caption{Comparison of four models with $(t,s)=(50,70)$.}\label{tab:syn_50_70}
\setlength{\tabcolsep}{1.55pt}
\renewcommand{\arraystretch}{1}
\resizebox{\linewidth}{!}{%
\begin{tabular}{@{}clrrr rrr@{}}
\toprule
\multirow{2}{*}{$n$} & \multirow{2}{*}{Model} & \multicolumn{3}{c}{No prior} & \multicolumn{3}{c}{Partial prior} \\
\cmidrule(lr){3-5}\cmidrule(lr){6-8}
 & & F-score & Rel. err. & Time (s) & F-score & Rel. err. & Time (s) \\
\midrule
\multirow{4}{*}{$100ts$} & G-L1 & .4389\,(.0028) & .0165\,(.0003) & 1683\,(138) & .8387\,(.0009) & .0114\,(.0002) & 472\,(158) \\
 & G-MCP & .4351\,(.0127) & .0180\,(.0040) & 1800\,(-) & .8387\,(.0009) & .0114\,(.0002) & 1800\,(-) \\
 & KS-L1 & .7275\,(.0074) & .0018\,(.0001) & 1\,(1) & .8317\,(.0032) & .0016\,(.0001) & 1\,(1) \\
 & KS-MCP & \textbf{1.0000}\,(.0000) & \textbf{.0013}\,(.0001) & 2\,(1) & \textbf{1.0000}\,(.0000) & \textbf{.0013}\,(.0001) & 1\,(1) \\
\addlinespace[3pt]
\multirow{4}{*}{$10ts$} & G-L1 & .4076\,(.0029) & .0508\,(.0006) & 1609\,(201) & .8249\,(.0018) & .0351\,(.0005) & 473\,(34) \\
 & G-MCP & .4084\,(.0027) & .0509\,(.0005) & 1800\,(-) & .8249\,(.0018) & .0351\,(.0005) & 1800\,(-) \\
 & KS-L1 & .7335\,(.0095) & .0053\,(.0001) & 1\,(1) & .8371\,(.0055) & .0047\,(.0001) & 1\,(1) \\
 & KS-MCP & \textbf{.9903}\,(.0010) & \textbf{.0046}\,(.0001) & 2\,(1) & \textbf{.9915}\,(.0008) & \textbf{.0045}\,(.0001) & 1\,(1) \\
\addlinespace[3pt]
\multirow{4}{*}{$ts$} & G-L1 & .2844\,(.0213) & .1701\,(.0765) & 1797\,(12) & .7641\,(.0037) & .1025\,(.0012) & 650\,(165) \\
 & G-MCP & .3001\,(.0279) & .1752\,(.0657) & 1800\,(-) & .7641\,(.0037) & .1025\,(.0012) & 1800\,(-) \\
 & KS-L1 & .7329\,(.0067) & .0163\,(.0003) & 1\,(1) & .8366\,(.0043) & .0148\,(.0002) & 1\,(1) \\
 & KS-MCP & \textbf{.9357}\,(.0053) & \textbf{.0152}\,(.0003) & 2\,(1) & \textbf{.9538}\,(.0033) & \textbf{.0143}\,(.0002) & 1\,(1) \\
\addlinespace[3pt]
\multirow{4}{*}{$0.1ts$} & G-L1 & .0681\,(.0044) & .4273\,(.2227) & 1700\,(213) & .5537\,(.0073) & .2516\,(.0014) & 838\,(63) \\
 & G-MCP & .0601\,(.0180) & .3733\,(.0914) & 1800\,(-) & .5537\,(.0073) & .2516\,(.0014) & 1800\,(-) \\
 & KS-L1 & .7134\,(.0061) & \textbf{.0499}\,(.0013) & 1\,(1) & .8166\,(.0046) & \textbf{.0452}\,(.0014) & 1\,(1) \\
  & KS-MCP & \textbf{.7821}\,(.0074) & .0500\,(.0013) & 2\,(1) & \textbf{.8536}\,(.0059) & .0454\,(.0015) & 1\,(1) \\
\bottomrule
\end{tabular}%
}
\end{table}
Table~\ref{tab:syn_40_50} presents the results for small-scale problems with $(t,s)=(40,50)$.
Under the no-prior setting, the poor performance of G-L1 (F-scores $<0.5$) and KS-L1 (F-scores $<0.75$) suggests that the $\ell_1$ penalty is insufficient for structure recovery. Although G-MCP sometimes achieves higher F-scores than G-L1, it suffers from a much higher relative error compared to KS-MCP. Moreover, its relative error increases as the sample size decreases. In contrast, KS-MCP remains robust, maintaining high F-scores and low relative errors in all sample settings. When partial prior information is available, the F-scores of all models improve. For example, the F-score of G-L1 at $n=ts$ increases from 0.3133 to 0.7689. KS-MCP consistently achieves the highest F-scores and the lowest relative errors for $n\geq ts$. At $n=0.1ts$, its relative errors are comparable to those of KS-L1.

As we scale up the dimensions to $(t,s)=(50,70)$, the results in Table~\ref{tab:syn_50_70} highlight the limitations of standard approaches. In the no-prior setting, both Gaussian models yield F-scores below $0.5$ across all sample sizes. KS-L1 improves upon these Gaussian baselines by utilizing the Kronecker-sum structure, yet it still yields lower F-scores than KS-MCP and higher relative errors for $n\geq ts$, with comparable relative errors at $n=0.1ts$. KS-MCP achieves mean F-scores above $0.78$ even at $n=0.1ts$ and the lowest mean relative errors for $n\geq ts$. Incorporating partial prior information leads to marked improvements in G-L1, G-MCP and KS-L1. G-MCP completes only 5--6 DCA iterations in 1800 seconds, remaining close to its G-L1 initialization. The two models thus yield identical F-scores and relative errors to four decimal places.

\begin{table}[!t]
\centering
\caption{Comparison of KS-L1 and KS-MCP with $(t,s)=(80,100)$.}\label{tab:syn_80_100}
\setlength{\tabcolsep}{1.55pt}
\renewcommand{\arraystretch}{1}
\resizebox{\linewidth}{!}{%
\begin{tabular}{@{}clrrr rrr@{}}
\toprule
\multirow{2}{*}{$n$} & \multirow{2}{*}{Model} & \multicolumn{3}{c}{No prior} & \multicolumn{3}{c}{Partial prior} \\
\cmidrule(lr){3-5}\cmidrule(lr){6-8}
 & & F-score & Rel. err. & Time (s) & F-score & Rel. err. & Time (s) \\
\midrule
\multirow{2}{*}{$100ts$} & KS-L1 & .7188\,(.0041) & .0015\,(.0001) & 1\,(1) & .8262\,(.0030) & .0014\,(.0001) & 1\,(1) \\
 & KS-MCP & \textbf{1.0000}\,(.0000) & \textbf{.0009}\,(.0001) & 3\,(1) & \textbf{1.0000}\,(.0000) & \textbf{.0009}\,(.0001) & 2\,(1) \\
\addlinespace[3pt]
\multirow{2}{*}{$10ts$} & KS-L1 & .7279\,(.0042) & .0037\,(.0001) & 1\,(1) & .8337\,(.0036) & .0033\,(.0001) & 1\,(1) \\
 & KS-MCP & \textbf{.9912}\,(.0015) & \textbf{.0031}\,(.0001) & 4\,(1) & \textbf{.9914}\,(.0014) & \textbf{.0031}\,(.0001) & 3\,(1) \\
\addlinespace[3pt]
\multirow{2}{*}{$ts$} & KS-L1 & .7335\,(.0047) & .0109\,(.0001) & 1\,(1) & .8373\,(.0028) & .0098\,(.0001) & 1\,(1) \\
 & KS-MCP & \textbf{.9513}\,(.0022) & \textbf{.0099}\,(.0001) & 5\,(1) & \textbf{.9678}\,(.0025) & \textbf{.0092}\,(.0002) & 3\,(1) \\
\addlinespace[3pt]
\multirow{2}{*}{$0.1ts$} & KS-L1 & .7170\,(.0074) & \textbf{.0336}\,(.0004) & 1\,(1) & .8223\,(.0047) & \textbf{.0303}\,(.0004) & 1\,(1) \\
 & KS-MCP & \textbf{.8031}\,(.0052) & \textbf{.0336}\,(.0004) & 4\,(1) & \textbf{.8719}\,(.0051) & .0304\,(.0004) & 3\,(1) \\
\bottomrule
\end{tabular}%
}
\end{table}
\begin{table}[!t]
\centering
\caption{Comparison of KS-L1 and KS-MCP with $(t,s)=(150,200)$.}\label{tab:syn_150_200}
\setlength{\tabcolsep}{1.55pt}
\renewcommand{\arraystretch}{1}
\resizebox{\linewidth}{!}{%
\begin{tabular}{@{}clrrr rrr@{}}
\toprule
\multirow{2}{*}{$n$} & \multirow{2}{*}{Model} & \multicolumn{3}{c}{No prior} & \multicolumn{3}{c}{Partial prior} \\
\cmidrule(lr){3-5}\cmidrule(lr){6-8}
 & & F-score & Rel. err. & Time (s) & F-score & Rel. err. & Time (s) \\
\midrule
\multirow{2}{*}{$100ts$} & KS-L1 & .7114\,(.0031) & .0010\,(.0001) & 3\,(1) & .8211\,(.0021) & .0009\,(.0001) & 3\,(1) \\
 & KS-MCP & \textbf{.9856}\,(.0008) & \textbf{.0005}\,(.0001) & 10\,(1) & \textbf{.9865}\,(.0008) & \textbf{.0005}\,(.0001) & 6\,(1) \\
\addlinespace[3pt]
\multirow{2}{*}{$10ts$} & KS-L1 & .7232\,(.0034) & .0018\,(.0001) & 3\,(1) & .8295\,(.0018) & \textbf{.0016}\,(.0001) & 3\,(1) \\
 & KS-MCP & \textbf{.9620}\,(.0023) & \textbf{.0014}\,(.0001) & 10\,(1) & \textbf{.9423}\,(.0202) & .0018\,(.0004) & 7\,(1) \\
\addlinespace[3pt]
\multirow{2}{*}{$ts$} & KS-L1 & .7159\,(.0035) & .0048\,(.0001) & 3\,(1) & .8223\,(.0023) & \textbf{.0043}\,(.0001) & 3\,(1) \\
 & KS-MCP & \textbf{.8547}\,(.0382) & \textbf{.0047}\,(.0001) & 11\,(3) & \textbf{.9029}\,(.0122) & \textbf{.0043}\,(.0001) & 8\,(2) \\
\addlinespace[3pt]
\multirow{2}{*}{$0.1ts$} & KS-L1 & .6666\,(.0030) & \textbf{.0141}\,(.0001) & 3\,(1) & .7784\,(.0019) & \textbf{.0127}\,(.0002) & 3\,(1) \\
 & KS-MCP & \textbf{.7057}\,(.0119) & .0143\,(.0002) & 12\,(4) & \textbf{.7882}\,(.0034) & .0130\,(.0001) & 9\,(1) \\
\bottomrule
\end{tabular}%
}
\end{table}

Table~\ref{tab:syn_80_100} summarizes the results for the large-scale problem with $(t,s)=(80,100)$. KS-MCP  consistently achieves higher F-scores than KS-L1, with the largest gap observed at $n=100ts$ ($1.0000$ vs.\ $0.7188$ without prior information). The benefit of partial prior information for KS-MCP is most pronounced at $n=0.1ts$, where its F-score increases from $0.8031$ to $0.8719$. Although slightly more computationally demanding than KS-L1, KS-MCP achieves these improvements with mean running times of no more than 5 seconds across all settings. Finally, we evaluate the KS-structured models on large-scale problems with $(t,s)=(150,200)$. As shown in Table~\ref{tab:syn_150_200}, the two methods achieve comparable relative errors. However, KS-MCP consistently achieves higher F-scores.

Overall, KS-MCP achieves the highest mean F-score across all 32 settings in Tables~\ref{tab:syn_40_50}--\ref{tab:syn_150_200}. Its mean relative error is generally no higher than that of KS-L1 for $n\geq ts$ and differs by at most $0.0003$ for $n=0.1ts$.

\subsection{Model comparison on real data}
\label{sec:real}
To demonstrate the practical applicability of KS-MCP, we analyze two real-world matrix-variate datasets. The first dataset consists of historical stock prices from the Dow Jones Industrial Average (DJIA), used to uncover the dependency network among the stocks. The second dataset contains sea surface temperature (SST) measurements over the Pacific Ocean, allowing us to study  spatial climate dependencies. In this analysis, we focus our comparison on KS-MCP and KS-L1. The Gaussian models (G-L1 and G-MCP) are excluded, as they estimate a joint precision matrix without enforcing the Kronecker-sum structure, making it difficult to extract interpretable row and column Laplacian components. We use the same setting as in Section~\ref{sec:setup}.

\subsubsection{DJIA stock dependency analysis}
We first analyze the dependency structure of DJIA using data from the Kaggle repository\footnote{\url{https://www.kaggle.com/datasets/szrlee/stock-time-series-20050101-to-20171231}}. The dataset comprises $t=31$ stocks, each with $s=5$ daily features (Open, High, Low, Close, Volume), recorded over $n=3018$ trading days from 2006 to 2017. We apply both KS-MCP and KS-L1 to estimate the row and column Laplacians. Both methods converge efficiently within 7 seconds. 

\begin{figure}[!t]
	\centering
    \includegraphics[width=0.95\textwidth]{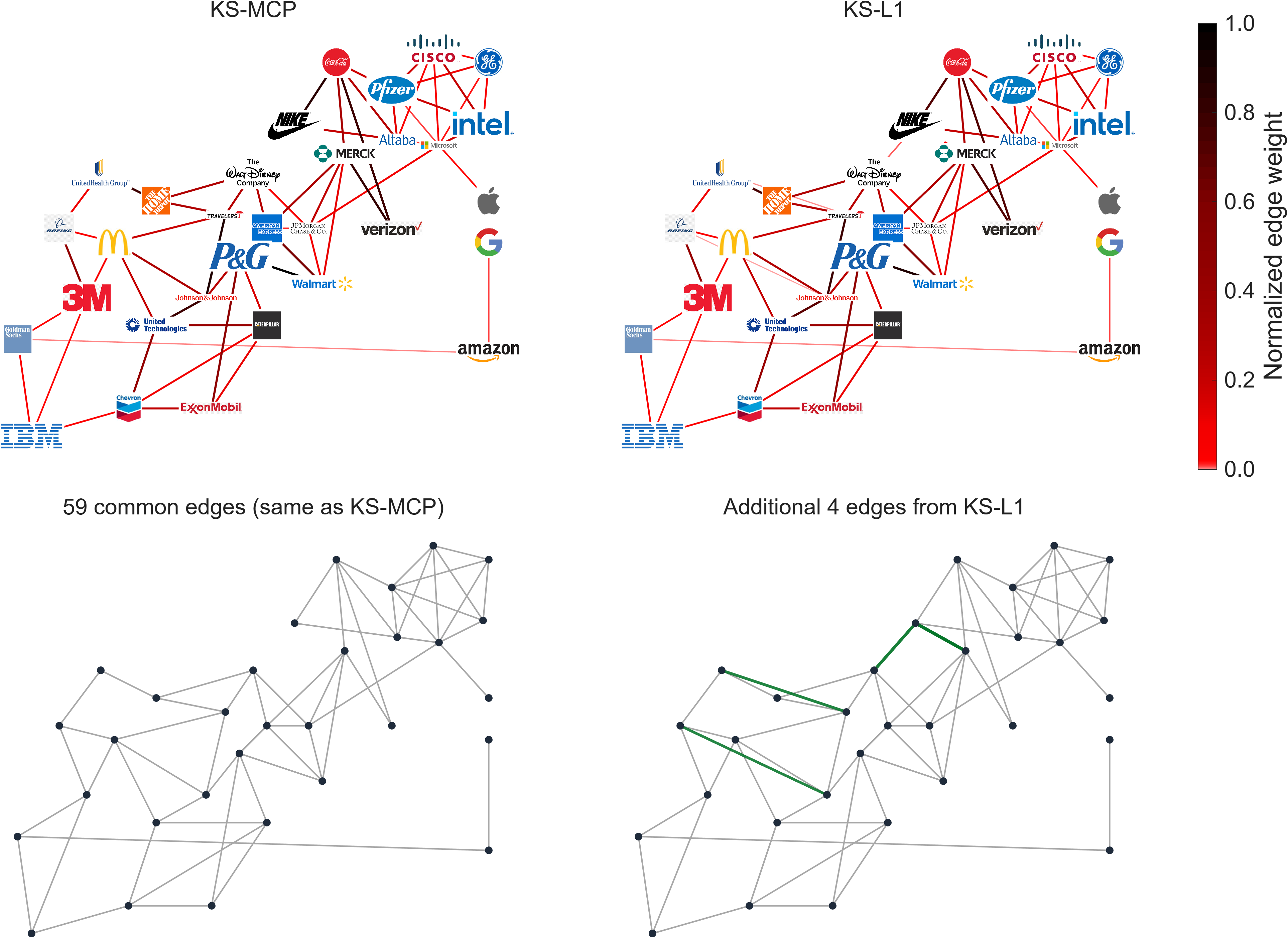}
	\caption{Estimated stock dependency networks, with all nonzero edges shown. Top: weighted networks estimated by KS-MCP (left) and KS-L1 (right). The bottom panels show the 59 common edges in gray and the four additional edges unique to KS-L1 in green.}
	\label{fig:stock-MCP}
\end{figure}

Figure~\ref{fig:stock-MCP} displays the estimated stock dependency networks (row Laplacians $\hat{\Gamma}$). The edge weights are normalized to $[0,1]$, where red indicates weak connections and black denotes strong ones. Both KS-MCP and KS-L1 successfully capture dominant market relationships. For instance, the node corresponding to Coca-Cola is of high degree, having interactions with  many other companies. This phenomenon is similarly observed for other consumer-oriented companies such as P\&G, Walmart, McDonald’s, and Disney. To quantitatively evaluate the estimated networks, we group the 31 stocks
into eight sectors based on the 2017 S\&P Dow Jones Indices report\footnote{\url{https://www.spglobal.com/spdji/en/documents/commentary/djia-year-end-2017-in-review.pdf}}. We define sector agreement as the proportion of stock pairs for which
an edge is present if and only if both stocks are in the same sector. KS-MCP achieves slightly higher sector agreement than KS-L1 ($80.2\%$ vs.\ $79.8\%$) while yielding a sparser network (59 vs.\ 63 edges).

\subsubsection{Pacific Ocean SST analysis}
We analyze the Pacific Ocean SST dataset provided in the seasonal forecasting repository\footnote{\url{https://github.com/Willett-Group/gtv_forecasting}}. The dataset contains monthly SST observations for the summer months (July–October) from 1940 to 2018, gridded at a spatial resolution of $10^{\circ}\times 10^{\circ}$ in latitude and longitude. We organize the data into matrices of dimension $(t,s) = (4,220)$, where the $t=4$ rows correspond to the summer months and the $s=220$ columns correspond to the spatial grid points. The sample size is $n=79$, representing the number of years covered by the dataset.
We apply KS-MCP and KS-L1 to examine the spatial climate dependency structure revealed by the estimated column Laplacian $\hat{\Omega}$. Both methods converge within 90 seconds. 
\begin{figure}[!h]
	\centering
    \includegraphics[width=\textwidth]{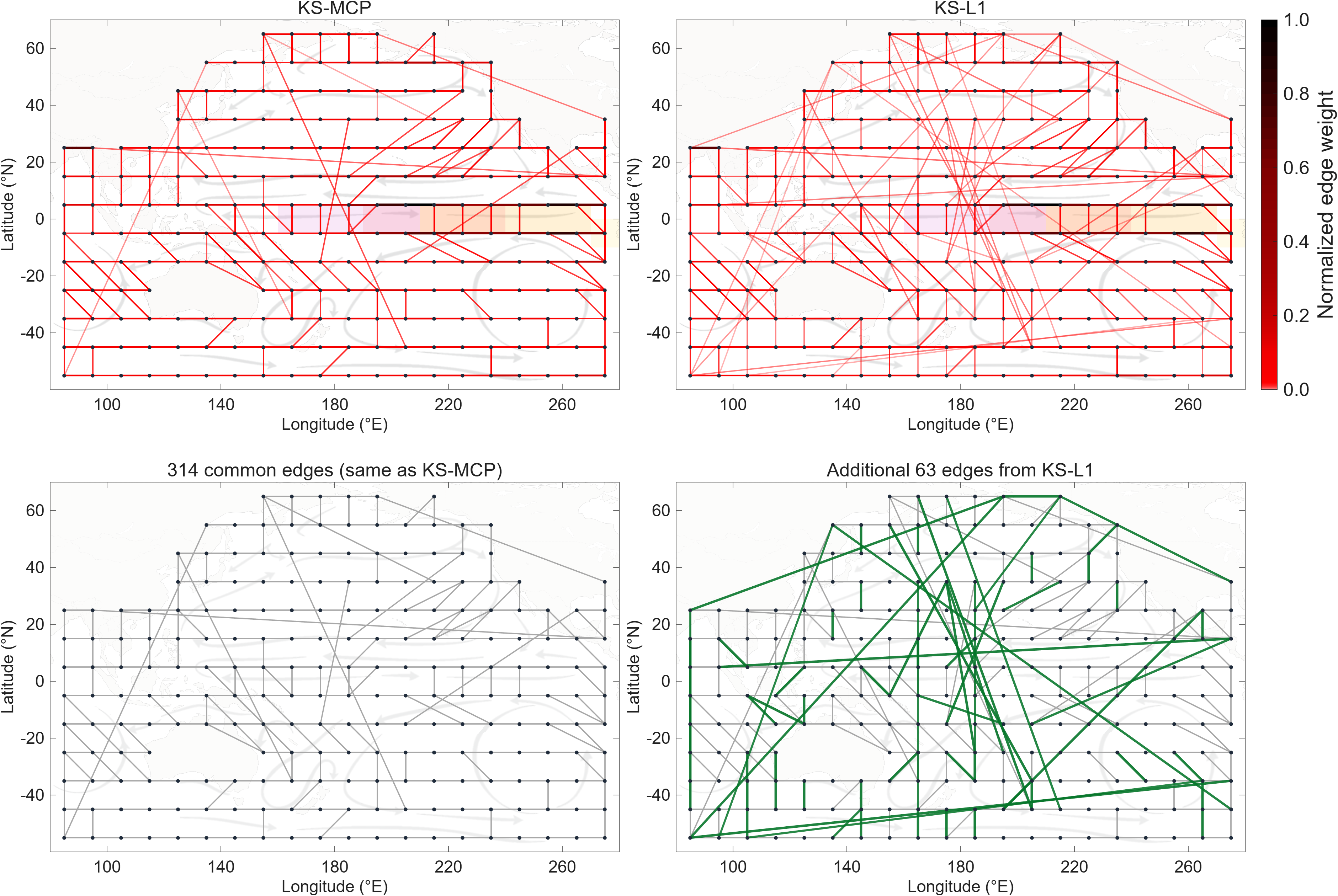}
	\caption{Estimated spatial dependency networks on the SST data, with all nonzero edges shown. Top: weighted networks estimated by KS-MCP (left) and KS-L1 (right).
    The colored shading in the top panels indicates the Ni\~no regions. The bottom panels show the 314 common edges in gray and the 63 additional edges unique to KS-L1 in green.}
	\label{fig:climate-KSMCP}
\end{figure}

Figure~\ref{fig:climate-KSMCP} shows the graph structures over the Pacific Ocean.
Adopting the same visualization scheme as in Figure~\ref{fig:stock-MCP}, edge colors denote normalized weights ranging from red (weak) to black (strong), overlaid on a background indicating major surface currents. The KS-MCP method produces a clean and informative structure over the Pacific Ocean. The estimated edges align closely with the major surface currents, capturing the dominant flow along the equator and several circulation pathways. To quantitatively evaluate the estimated spatial networks,
we consider two sets of reference regions. The first comprises the Ni\~no~3, 3.4, and 4 regions\footnote{\url{https://psl.noaa.gov/enso/dashboard.html}}, and the second comprises the three regions used to define the Tripole Index for the Interdecadal Pacific Oscillation~\cite{Henley2015}. For each region, we compute weighted conductance~\cite{YangLeskovec2012} to measure the relative strength of connections crossing its boundary. Lower values indicate better regional separation. KS-MCP achieves slightly lower mean conductance than KS-L1 for both sets of regions (0.2028 vs.\ 0.2034 and 0.1194 vs.\ 0.1204, respectively) while yielding a sparser network (314 vs.\ 377 edges).

\section{Conclusion}
\label{sec:conclusion}
In this work, we exposed a fundamental limitation of the $\ell_1$ penalty in the KS-structured Laplacian model. We rigorously demonstrated that rather than promoting sparsity, increasing the $\ell_1$ regularization parameter counterintuitively drives the solution toward fully dense factor graphs. Motivated by this theoretical insight, we proposed a KS-structured  Laplacian model with nonconvex regularization to reliably recover sparse and interpretable graphs, and established sufficient conditions for exact edge recovery and the oracle property under MCP regularization. To overcome the computational bottleneck posed by the complex log-determinant of the KS term, we  developed an inexact proximal DC algorithm, in which each subproblem is efficiently solved via an alternating direction method of multipliers. In particular, we reduced the joint proximal mapping of the KS log-determinant term to a strongly convex optimization problem in $t+s$ eigenvalues. We established subsequential convergence to critical points and derived computable inexactness certificates that are practically implementable and can be evaluated with minimal extra computational effort. Extensive numerical experiments on synthetic, financial, and climate datasets confirm that our proposed  model outperforms existing models in sparsity recovery, estimation accuracy, and interpretability. Several directions remain open for further investigation, including extensions to dynamic graph structures and scalable distributed implementations. We believe that this framework provides a mathematically grounded foundation for structured graph learning in high-dimensional matrix-variate settings.

\begin{appendices}
    \section{Proof of Theorem~\ref{thm:MCP_sparse_recovery} and an extension}
	\label{pf:MCP_sparse_recovery}
\begin{proof}
Write $X=(\Gamma,\Omega)$,
$X_0=(\Gamma_0,\Omega_0)$, $\Sigma_0=(\Omega_0\oplus\Gamma_0)^\dagger$, $\mathcal T=\operatorname{span}(\mathcal L^t(A_t)\times\mathcal L^s(A_s))$,
and $K(X)=\Omega\oplus\Gamma+J_{ts}$.
On the domain $K(X)\succ0$, we define the unpenalized loss by
\[
    \ell(X)=-\log\det K(X)+\langle\Gamma,R\rangle
    +\langle\Omega,W\rangle.
\]
Note that every feasible $X$ satisfies $X-X_0\in\mathcal T$. For any $Q=(U,V)\in\mathcal T$, let $\Delta=V\oplus U$.
Since $K(X_0)^{-1}=\Sigma_0+J_{ts}$ and $\Delta J_{ts}=0$, we have
\begin{align}\label{eq:projected_score}
    D\ell(X_0)[Q]
    &=\langle S-\Sigma_0,\Delta\rangle \notag\\
    &=\langle(R-R_0,W-W_0),Q\rangle=\langle\Pi_{\mathrm{prior}}(R-R_0,W-W_0),Q\rangle.
\end{align}
Consequently, $|D\ell(X_0)[Q]|\leq\eta\|Q\|$.

Let $\beta_0$ be the smallest positive edge weight among the two true graphs $\Gamma_0$ and $\Omega_0$. Set $K_0=K(X_0)$ and $ \mu_0=\min \{\lambda_2(\Gamma_0), \lambda_2(\Omega_0)\}$, where $\lambda_2(\cdot)$ denotes the second smallest eigenvalue. Fix any $r$ satisfying  $0<r<\min\{ \sqrt{2}\beta_0, \mu_0/\sqrt{2}\}.$  For any $X\in X_0+\mathcal T$ with $\|X-X_0\|\leq r$, write $K=K(X)$.  Since $K{1}_{ts}={1}_{ts}$, $K_0 \succeq \mu_0 I$ on ${1}_{ts}^\perp$, and $\|K-K_0\|_2 \leq \sqrt{2}r < \mu_0$, we have $K\succ 0$. For any $Q\!\in\!\mathcal{T}$, 
\begin{align}\label{eq:restricted_hessian} 
 D^2\ell(X)[Q,Q]=\|K^{-1/2}\Delta K^{-1/2}\|^2 = \operatorname{vec}(\Delta)^\top (K^{-1}\!\otimes \!K^{-1}) \operatorname{vec}(\Delta).
\end{align}
Let $h_{\min}$ and $h_{\max}$ be the smallest and largest eigenvalues of the Hessian of $\ell$ at $X_0$ restricted to $\mathcal T$, respectively. By \eqref{eq:restricted_hessian} and the injectivity of $Q \mapsto \Delta$ on $\mathcal{T}$, we see that $h_{\min} >0$. Moreover, for any $Q\in\mathcal T$,
\begin{align}\label{eq:restricted_hessian_0} 
 h_{\min} \|Q\|^2 \leq D^2 \ell(X_0)[Q,Q] \leq h_{\max}\|Q\|^2.
 \end{align}
Applying \eqref{eq:restricted_hessian} and \eqref{eq:restricted_hessian_0}  at $X_0$ in the direction $X-X_0$ and using $(K-K_0)1_{ts}=0_{ts}$ and $K_0 \succeq \mu_0 I_{ts}$ on $1_{ts}^\perp$, we obtain
$$
\begin{aligned}
\|K_0^{-1/2}(K-K_0)K_0^{-1/2}\|_2 &\leq \min \{\sqrt{h_{\max}}\|X-X_0\|, \|K-K_0\|_2/ \mu_0 \} \\
& \leq r\min\{ \sqrt{h_{\max}}, \sqrt{2}/\mu_0 \} =: u<1,
\end{aligned}
$$
where the last inequality follows as $r<\mu_0/\sqrt{2}$. Hence, $(1-u)K_0 \preceq K \preceq (1 + u)K_0$, which implies $\frac{K_0^{-1} \otimes K_0^{-1}}{(1+u)^2} \preceq K^{-1} \otimes K^{-1} \preceq \frac{K_0^{-1}\otimes K_0^{-1}}{(1-u)^2}$. Taking quadratic forms with $\operatorname{vec}(\Delta)$ and using \eqref{eq:restricted_hessian} gives
$$
\frac{D^2\ell(X_0)[Q,Q]}{(1+u)^2} \leq D^2\ell(X)[Q,Q] \leq \frac{D^2\ell(X_0)[Q,Q]}{(1-u)^2}.
$$
Hence, by \eqref{eq:restricted_hessian_0}, for any $Q\in\mathcal{T}$,
\begin{equation}\label{eq: Hessian_bound}
    \kappa\|Q\|^2
    \leq D^2\ell(X)[Q,Q]
    \leq \bar{\kappa}\|Q\|^2, \ \kappa=\frac{h_{\min}}{(1+u)^2},
    \
    \bar{\kappa}=\frac{h_{\max}}{(1-u)^2}.
\end{equation}

(i) For any feasible point $X$ of problem~\eqref{eq:KS-nonconvex0} with $K(X)\succ0$, set $d_X:=\|X-X_0\|$. By \eqref{eq:projected_score} and \eqref{eq: Hessian_bound}, when $d_X\leq r$, we have $\ell(X)-\ell(X_0) \geq\frac{\kappa}{2}d_X^2-\eta d_X$. For $d_X\geq r$, applying this inequality at $X_r=X_0+(r/d_X)(X-X_0)$ and using the convexity of $\ell$ yields
\begin{equation}\label{eq:global_loss_bound}
    \ell(X)-\ell(X_0)
    \geq\frac{d_X}{r}(\ell(X_r)-\ell(X_0))
    \geq\left(\frac{\kappa r}{2}-\eta\right)d_X.
\end{equation}
Write the objective of \eqref{eq:KS-nonconvex0} as $F_\lambda(X)=\ell(X)+sp(\Gamma)+tp(\Omega)$. Let $N_0=s|\mathcal E_t^0|+t|\mathcal E_s^0|$. Under  $\eta<\kappa r/2$, define
\[
    \lambda_{\mathrm{up}}
    :=\min\left\{
     (\beta_0-r /\sqrt{2})/{\nu},
    \sqrt{{(\kappa r^2/2-\eta r)}/{(\nu N_0)}}
    \right\}.
\]
For $\lambda<\lambda_{\mathrm{up}}$, all true edge weights exceed $\nu\lambda$, so
$F_\lambda(X_0)-\ell(X_0)=\nu\lambda^2N_0$. By \eqref{eq:global_loss_bound} and the nonnegativity of MCP, for any $d_X\geq r$,
\[
    F_\lambda(X)-F_\lambda(X_0)
    \geq{\kappa r^2}/{2}-\eta r
    -\nu\lambda^2N_0>0.
\]
Thus minimizing $F_\lambda$ over the feasible set is equivalent to minimizing it over the feasible points satisfying $\|X-X_0\|\leq r$. By continuity and compactness, a global minimizer exists, and every global minimizer $\widehat X=(\widehat\Gamma,\widehat\Omega)$ satisfies $\|\widehat X-X_0\|<r$.

By symmetry, every true edge of $\widehat X$ has weight at least $\beta_0-d_{\widehat X} /\sqrt{2}>\nu\lambda$. Thus, $F_\lambda(\widehat X)-\ell(\widehat X)
\geq F_\lambda(X_0)-\ell(X_0)$, and consequently,
\[
    0\geq F_\lambda(\widehat X)-F_\lambda(X_0)
    \geq\frac{\kappa}{2}d_{\widehat X}^2-\eta d_{\widehat X},
\]
which implies $d_{\widehat X}\leq2\eta/\kappa$. Next, let $E_{ij}^{(d)}=(e_i-e_j)(e_i-e_j)^\top$ and define 
\[
    \mathcal D
    :=\{((E_{ij}^{(t)},{0}_{s\times s}),s):
          (i,j)\in\mathcal E_t\setminus\mathcal E_t^0\}
    \cup
      \{(({0}_{t\times t},E_{ij}^{(s)}),t):
          (i,j)\in\mathcal E_s\setminus\mathcal E_s^0\}.
\]

If $\mathcal D=\emptyset$, we set $\lambda_{\mathrm{low}}=0$. Since all true edges have strictly positive estimated weights and no extra edges are allowed, exact edge recovery follows.

Now suppose that $\mathcal D\neq\emptyset$. For each $(Q,c)\in\mathcal D$, let $w$ be the corresponding edge weight of $\widehat X$ and set $b(Q)=\max\{0,-D\ell(X_0)[Q]\}$. Since $\|Q\|=2$ and $\sqrt{2}w\leq d_{\widehat X}\leq2\eta/\kappa$, integrating the Hessian along the segment from $X_0$ to $\widehat X$ and using \eqref{eq: Hessian_bound} yields
\[
    D\ell(\widehat X)[Q]
    \geq D\ell(X_0)[Q]-\bar{\kappa}d_{\widehat X}\|Q\|
    \geq-b(Q)-4\bar{\kappa}\eta/\kappa.
\]
Define
$\displaystyle
    \lambda_{\mathrm{low}}
    :=\max_{(Q,c)\in\mathcal D}
    \left\{
    \sqrt{2}\eta/(\kappa\nu)+(b(Q)+4\bar{\kappa}\eta/\kappa)/(2c)
    \right\}.
$
If $\lambda>\lambda_{\mathrm{low}}$ and $w>0$ for some $(Q,c)\in\mathcal D$, then $w\leq\sqrt{2}\eta/\kappa<\nu\lambda$, so
\[
    \left.\frac{d}{da}F_\lambda(\widehat X+aQ)\right|_{a=0}
    =D\ell(\widehat X)[Q]+2c(\lambda-w/\nu)>0.
\]
Thus, a sufficiently small step along $-Q$ is feasible and strictly decreases $F_\lambda$, contradicting the global optimality of $\widehat X$. Hence, all extra candidate edges have zero estimated weights, proving~(i).

       (ii) Let $\mathcal T_0=\operatorname{span}(\mathcal L^t(A_t^0)\times\mathcal L^s(A_s^0))$. Since all true edge weights of $\widehat X$ exceed $\nu\lambda$, sufficiently small steps of either sign along any $Q\in\mathcal T_0$ are feasible and leave the penalty unchanged. The optimality of $\widehat X$ in \eqref{eq:KS-nonconvex0} therefore implies
\begin{equation}\label{eq:oracle_stationarity}
    D\ell(\widehat X)[Q]=0,\qquad Q\in\mathcal T_0.
\end{equation}
By the strict convexity of $\ell$ on its domain restricted
to $\mathcal T_0$, every global minimizer of
\eqref{eq:KS-nonconvex0} coincides with the unique solution of the oracle problem.

(iii) Let $Q=(U,V)=\widehat X-X_0\in\mathcal T_0$ and $\Delta=V\oplus U$. Set $L = \lambda_{\max}(\Gamma_0) + \lambda_{\max}(\Omega_0) + \sqrt{2}r$. Since $\Delta{1}_{ts}=0$, \eqref{eq:restricted_hessian} yields $D^2\ell(X)[Q,Q]\geq \|\Delta\|^2/L^2$ for all $X\in [X_0, \widehat{X}]$. Integrating  and using \eqref{eq:projected_score} and \eqref{eq:oracle_stationarity}, we obtain
\begin{align}\label{eq:precision_error_bound}
    {\|\Delta\|^2}/{L^2}
    \leq D\ell(\widehat X)[Q]-D\ell(X_0)[Q]=-\langle S-\Sigma_0,\Delta\rangle.
\end{align}
Define $\mathcal V_0=\{V\oplus U:(U,V)\in\mathcal T_0\}$ and $\mathcal S_0=\{H\in\mathcal V_0:\|H\|=1\}$. For $H\in\mathcal S_0$, let $X_H=\langle H,S-\Sigma_0\rangle$
and $B_H=\Sigma_0^{1/2}H\Sigma_0^{1/2}$. We may write $\operatorname{vec}(Z^{(k)})
=\Sigma_0^{1/2}g_k$, where $g_k$ are independent standard Gaussian vectors. Hence, $
X_H=\frac{1}{n}\sum_{k=1}^n
g_k^\top B_H g_k-\operatorname{tr}(B_H)$. Applying \cite[Eq.~(7)]{cortinovis2022randomized} and noting that $\|B_H\|_2\leq\|B_H\|\leq\|\Sigma_0\|_2$, we obtain
\[
    \mathbb P\big(
    |X_H|>2\|\Sigma_0\|_2
    (\sqrt{x/n}+x/n)
    \big)\leq 2e^{-x},\qquad x>0.
\]
Since $\dim\mathcal V_0=|\mathcal E_t^0|+|\mathcal E_s^0|$, $\mathcal S_0$ admits a $1/2$-net $\mathcal N_0$ with $|\mathcal N_0|\leq5^{\dim\mathcal V_0}=e^{t_0}$ \cite[Corollary~4.2.11]{vershynin2026high}. The net approximation gives $M:=\sup_{H\in\mathcal S_0}|X_H|\leq 2\max_{H\in\mathcal N_0}|X_H|$. Together with the union bound, this yields
\[
    \mathbb P\big(
    M >4\|\Sigma_0\|_2
    (\sqrt{x/n}+x/n)
    \big)\leq 2e^{t_0-x}.
\]
Since $\Delta\in\mathcal V_0$, \eqref{eq:precision_error_bound} implies $\|\Delta\|\leq L^2M$.
Taking $x=t_0+\log(2/\delta)$ proves (iii) with $C=4L^2\|\Sigma_0\|_2=4L^2/\mu_0$.
\qed
\end{proof}

\begin{remark}\label{rem:ks-mcp-retained-edges}
     Suppose the prior omits some true edges, i.e.,
     $\mathcal E_t^0\not\subseteq\mathcal E_t$ or
     $\mathcal E_s^0\not\subseteq\mathcal E_s$. Define the retained edge sets
     $\mathcal E_t^\star=\mathcal E_t\cap\mathcal E_t^0$ and
     $\mathcal E_s^\star=\mathcal E_s\cap\mathcal E_s^0$, and suppose that
     both retained graphs are connected. Obtain $\Gamma_\star$ and
     $\Omega_\star$ from $\Gamma_0$ and $\Omega_0$ by deleting the omitted
     edges and adjusting the diagonal entries to preserve zero row sums.
     Set $X_\star=(\Gamma_\star,\Omega_\star)$ and
     $\eta_\star=\|\Pi_{\mathrm{prior}}\nabla\ell(X_\star)\|$.
     Since $|D\ell(X_\star)[Q]|\leq\eta_\star\|Q\|$ for all $Q\in\mathcal T$,
     the proof of Theorem~\ref{thm:MCP_sparse_recovery}(i)--(ii) applies with
     $X_0$, $(\mathcal E_t^0,\mathcal E_s^0)$, and $\eta$ replaced by
     $X_\star$, $(\mathcal E_t^\star,\mathcal E_s^\star)$, and $\eta_\star$,
     respectively, in the definitions of the tuning constants. If $\eta_\star<\kappa r/2$ and $\lambda_{\mathrm{low}}<\lambda<\lambda_{\mathrm{up}}$, then problem~\eqref{eq:KS-nonconvex0} with MCP has a unique global minimizer
     with edge sets $\mathcal E_t^\star$ and $\mathcal E_s^\star$. This minimizer equals the unpenalized oracle estimate on the retained edges.
 \end{remark}

	\section{Supporting Lemmas}
	To facilitate both theoretical analysis and algorithmic design, we summarize in this appendix several auxiliary lemmas together with their detailed proofs. In particular, the recession function is important in our analysis of the asymptotic behavior for the relevant functions; see \cite[Section 8]{rockafellar1997convex} for its definition and basic properties.
	\begin{lemma}\label{lemma:recession_cone}
		Let $\mathcal{X}$ be a finite-dimensional Hilbert space. For a given \(C\in\mathbb S^d\), define
        $g_1:\mathbb{S}^d \to (-\infty, +\infty]$ by
		$$
		g_1(X):= \begin{cases}
			- \log\det(X+ C), & \text{if } X + C\in \mathbb{S}^d_{++}, \\
			+\infty, & \text{otherwise},
		\end{cases}
		$$
		and let $g_2: \mathcal{X} \to (-\infty, +\infty]$ be a closed proper convex and positively homogeneous function satisfying ${0}\in\operatorname{dom}(g_2)$.
		Let  $\mathcal{T}:\mathcal{X}\to \mathbb{S}^d$ be a linear mapping, and assume that $g_0 := g_1 \circ \mathcal{T} + g_2$ is not identically $+\infty$. Then the function $g_0$ is closed proper convex, and its recession function takes the form of
\begin{align}\label{eq:recession_cone}
			g_0 0^+ = \delta_{\mathbb{S}^d_+} \circ \mathcal{T} + g_2.
		\end{align}
	\end{lemma}
	\begin{proof}
		Note that $g_1$ is closed proper  convex, and its recession function is  
        $g_10^+ = \delta_{\mathbb{S}^{d}_+}$ by \cite[Theorem 13.3]{rockafellar1997convex} and translation invariance. Since $\mathcal{T}$ is linear, it follows from  \cite[Theorem 9.5]{rockafellar1997convex} that $g_1\circ \mathcal{T}$ is closed and that its recession function is
		$$
		(g_1\circ \mathcal{T})0^+ = g_10^+ \circ \mathcal{T} = \delta_{\mathbb{S}^{d}_+}\circ \mathcal{T} . 
		$$
		Since $g_2$ is positive homogeneous with $0\in\operatorname{dom}(g_2)$, its recession function coincides with $g_2$ itself by \cite[Corollary 8.5.2]{rockafellar1997convex}. Therefore, by \cite[Theorem 9.3]{rockafellar1997convex}, the function $g_0$, as a sum of closed proper convex functions, is itself closed proper convex, and its recession function is given by \eqref{eq:recession_cone}.
        \qed
	\end{proof}
	
	\begin{lemma}\label{lm:KSl1-sol-uniqueness}
		Let $R\in\mathbb{S}^t_{+}$ and  $W\in\mathbb{S}^s_{+}$ be defined in \eqref{eq:covariance_matrices}. Consider the problem
		\begin{align}\label{pr:gen_form_KSl1}
			\min_{\Gamma, \Omega} \Big\{ g(\Gamma,\Omega)\!\coloneqq\! -\log\det(\Omega\!\oplus\!\Gamma\!+\!J_{ts})\!+\!\langle \Gamma, R\!+\!s\lambda I_t \rangle \!+\! \langle \Omega, W\!+\!t\lambda I_s \rangle \!+\! \delta_{\mathcal{K}}(\Gamma, \Omega) \Big\},
		\end{align}
		where $\lambda>0$ and $\mathcal{K}$ is a nonempty closed convex cone satisfying
		\begin{equation*}
			({0}_{t\times t},{0}_{s\times s}) \in \mathcal{K}\subseteq \{(\Gamma,\Omega)\in \mathbb{S}^t_+ \times \mathbb{S}^s_+ \mid  \Gamma {1}_t={0}_t,\ \Omega {1}_s={0}_s \}.
		\end{equation*}
		Here, $\delta_{\mathcal{K}}$ denotes the indicator function of  $\mathcal{K}$, and  the objective function $g$  is assumed not to be identically $+\infty$. Then problem \eqref{pr:gen_form_KSl1} admits a unique optimal solution.
	\end{lemma}
	\begin{proof}
		We first show that a solution to \eqref{pr:gen_form_KSl1} exists. By Lemma \ref{lemma:recession_cone}, the recession cone of $g$ can be written as 
		\begin{align*}
			&  \{(\Gamma, \Omega)\mid g 0^+(\Gamma,\Omega) \leq 0   \}  \\
			=&
			\{(\Gamma, \Omega)\mid \delta_{\mathbb{S}^{ts}_+} (\Omega\oplus\Gamma)
            + \langle \Gamma, R+s\lambda I_t \rangle + \langle \Omega, W+t\lambda I_s \rangle + \delta_{\mathcal{K}}(\Gamma, \Omega) \leq 0   \}.
		\end{align*}
		Since $R\in\mathbb{S}^t_{+}$, $W\in\mathbb{S}^s_{+}$,  and $\lambda>0$, we have
		$$
		\{(\Gamma, \Omega)\mid  g 0^+(\Gamma,\Omega) \leq 0   \} =
		\{({0}_{t\times t},{0}_{s\times s})\},
		$$
		which means $g$ has no directions of recession. By \cite[Theorem~27.1]{rockafellar1997convex}, the minimum set of problem \eqref{pr:gen_form_KSl1} is nonempty and compact.
		
		Next, we establish the uniqueness of the solution. Problem \eqref{pr:gen_form_KSl1} can be solved by considering
		\begin{align*}
			\min_{K\in\mathbb{S}^{ts}}    &\ -\log\det(K)+\langle K-J_{ts},S + \lambda I_{ts}\rangle \\
			{\rm s.t.}\ &\ \  K\in \widetilde{\mathcal{K}}:=\{\Omega\oplus\Gamma+J_{ts}\mid (\Gamma,\Omega) \in \mathcal{K}\},
		\end{align*}
		which admits a unique solution $K^*$ as the objective function is strictly convex on the closed proper convex set $\widetilde{\mathcal{K}}$. Suppose there are two distinct pairs $(\Gamma_1,\Omega_1), (\Gamma_2,\Omega_2)\in \mathcal{K}$ such that $K^* = \Omega_1\oplus\Gamma_1+J_{ts}=\Omega_2\oplus\Gamma_2+J_{ts}$, which means $(\Omega_1-\Omega_2) \oplus (\Gamma_1-\Gamma_2)={0}_{ts\times ts}$. This implies that $\Gamma_1-\Gamma_2 = \alpha I_t$ and $\Omega_1-\Omega_2 = -\alpha I_s$ for some scalar $\alpha$. The fact that both pairs are in $\mathcal{K}$ forces $\alpha=0$, which is a contradiction. Therefore, problem \eqref{pr:gen_form_KSl1} has a unique solution. 
		\qed
	\end{proof}
	
	\begin{lemma}\label{lemma:operator}
		Let $B\in\mathbb{R}^{d\times |\mathcal{E}|}$ denote the node–arc incidence matrix on $d$ nodes with edge set $\mathcal{E}$, and let $\mathcal{A}:\mathbb{S}^d\to\mathbb{R}^{|\mathcal{E}|}$ be the linear operator defined in \eqref{def-Amap}. Then, we have
		\begin{itemize}[itemsep=0.2em]
			\item[{\rm (i)}]
			$\mathcal{A} \mathcal{A}^* \! =\! |B|^\top|B|\!+\! 2I_{|\mathcal{E}|} $,
			where $|B|$ denotes the element-wise absolute value of $B$;
			\item[{\rm (ii)}]
			$\|\mathcal{A}\|_2 := \sup_{\|X\|=1} \|\mathcal{A}(X)\|  \leq 2\sqrt{|\mathcal{E}|}$.
		\end{itemize}
	\end{lemma}
	
	\begin{proof}
		(i) By the definition of $\mathcal{A}$ and $\mathcal{A}^*$, for any $\omega\in\mathbb{R}^{|\mathcal{E}|}$, we have
		\begin{align*}
			\mathcal{A} \mathcal{A}^* \omega
			\!=\! {\rm diag} \left(B^\top B{\rm Diag}(\omega)B^\top B \right)
			\!=\! \left( (B^\top B) \!\odot\! (B^\top B) \right) \omega \!=\! \left(|B|^\top|B| \!+\! 2I_{|\mathcal{E}|} \right) \omega.
		\end{align*}
		(ii) Given $X\in\mathbb{S}^d$, for each edge $e\in\mathcal{E}$, we see that $(\mathcal{A}X)_e = B_{:,e}^\top X B_{:,e} = \langle B_{:,e} B_{:,e}^\top, X  \rangle$.
		Hence,
		$$
		\|\mathcal{A}\|_2 \! =\! \sup_{\|X\|=1} \sqrt{\sum_{e\in\mathcal{E}} \big(\langle B_{:,e} B_{:,e}^\top, X \rangle \big)^2}\!\leq\! \sup_{\|X\|=1} \sqrt{\sum_{e\in\mathcal{E}} \big(\| B_{:,e} B_{:,e}^\top\| \cdot \|X \| \big)^2} \!=\! 2\sqrt{|\mathcal{E}|}.
		$$
		This completes the proof. \qed
	\end{proof}
	
	\begin{lemma}\label{lemma: gradients}
	Let $(Z_1,Z_2)\in\operatorname{dom}f$ admit the eigen-decompositions
	\[
	Z_1=P\operatorname{Diag}(\sigma)P^\top,\quad
	Z_2=Q\operatorname{Diag}(\mu)Q^\top
	\] 
	where $\sigma=(\sigma_1,\ldots,\sigma_t)$ and $\mu=(\mu_1,\ldots,\mu_s)$, $P$ and $Q$ are orthogonal with $P_{:,1}={1}_t/\sqrt t$ and $Q_{:,1}={1}_s/\sqrt s$. Let $d_{11}=\sigma_1+\mu_1+1$ and $d_{ij}=\sigma_i+\mu_j$ for $(i,j)\ne(1,1)$.
\begin{itemize}
  \item[{\rm (i)}]
		The gradients of $f$ in \eqref{def-ell} at $(Z_1,Z_2)$ can be computed as
		\begin{align*}
			\nabla_1 f(Z_1,Z_2)&=-P\operatorname{Diag}(r_1,\ldots,r_t)P^\top,
			& r_i&=\sum_{j=1}^s\frac{1}{d_{ij}},\quad i=1,\ldots,t,\\
			\nabla_2 f(Z_1,Z_2)&=-Q\operatorname{Diag}(q_1,\ldots,q_s)Q^\top,
			& q_j&=\sum_{i=1}^t\frac{1}{d_{ij}},\quad j=1,\ldots,s.
		\end{align*}
		\item[{\rm (ii)}]
		Define $\underline{\lambda}=\lambda_{\min}(Z_2\oplus Z_1+J_{ts})/\sqrt{2} = \min\limits_{i,j} d_{ij}/\sqrt{2}$.
		For any $H=(H_1,H_2)\in\mathbb S^t\times\mathbb S^s$ satisfying $\|H\|<\underline{\lambda}$, we have
		$(Z_1+H_1,Z_2+H_2)\in\operatorname{dom}f$ and
		\[
			\|\nabla f(Z_1+H_1,Z_2+H_2)-\nabla f(Z_1,Z_2)\|
			\leq \frac{(t+s)\|H\|}{2(\underline{\lambda}^2-\underline{\lambda}\|H\|)}.
		\]
	\end{itemize}
	\end{lemma}
	\begin{proof}
	(i) By the eigen-decompositions of $Z_1$ and $Z_2$, we see that
	\[
		f(Z_1,Z_2)=-\sum_{j=1}^s\sum_{i=1}^t\log d_{ij}.
	\]
	Then the derivative formula for spectral functions \cite[Theorem 1.1]{lewis1996derivatives} applied to $-\log\det(Z_2\oplus Z_1+J_{ts})$, together with the chain rule, gives the desired expressions for the gradients.

	(ii) Denote $Y=Z_2\oplus Z_1+J_{ts}$ and
	$Y_H=(Z_2+H_2)\oplus(Z_1+H_1)+J_{ts}$. Since
	\[
		\|Y_H-Y\|_2=\|H_2\oplus H_1\|_2
		\leq\|H_1\|_2+\|H_2\|_2\leq\sqrt{2}\|H\|,
	\]
	Weyl's inequality gives $\lambda_{\min}(Y_H)\geq\sqrt{2}(\underline{\lambda}-\|H\|)>0$.
	Thus $(Z_1+H_1,Z_2+H_2)\in\operatorname{dom}f$.
	We partition $Y^{-1}\in\mathbb R^{ts\times ts}$ into $s\times s$ blocks, denoted by
	$((Y^{-1})_{ij})_{i,j=1}^s$, where each block $(Y^{-1})_{ij}\in\mathbb R^{t\times t}$.
	Using the structure $Y=Z_2\otimes I_t+I_s\otimes Z_1+J_{ts}$, the chain rule gives
	\begin{equation*}
		\nabla_{Z_1}\log\det(Y)=\sum_{i=1}^s(Y^{-1})_{ii},\quad
		(\nabla_{Z_2}\log\det(Y))_{ij}=\operatorname{tr}((Y^{-1})_{ij}).
	\end{equation*}
	Consequently,  we have
	\begin{align*}
		\|\nabla_{Z_1}\log\det(Y_H)-\nabla_{Z_1}\log\det(Y)\|&\leq\sqrt{s}\,\|Y_H^{-1}-Y^{-1}\|,\\
		\|\nabla_{Z_2}\log\det(Y_H)-\nabla_{Z_2}\log\det(Y)\|&\leq\sqrt{t}\,\|Y_H^{-1}-Y^{-1}\|.
	\end{align*}
	Then we have
	\begin{equation*}
		\|\nabla f(Z_1+H_1,Z_2+H_2)-\nabla f(Z_1,Z_2)\|
		\leq\sqrt{t+s}\,\|Y_H^{-1}-Y^{-1}\|.
	\end{equation*}

	Next, we analyze the perturbation of the matrix inverse. Since $\|Y_H-Y\|\leq\sqrt{s}\|H_1\|+\sqrt{t}\|H_2\|\leq\sqrt{t+s}\|H\|$, we obtain
	\begin{align*}
		\|Y_H^{-1}-Y^{-1}\|
		&=\|Y_H^{-1}(Y-Y_H)Y^{-1}\|\\
		&\leq\|Y_H^{-1}\|_2\|Y_H-Y\|\|Y^{-1}\|_2
		\leq\frac{\sqrt{t+s}\|H\|}{2(\underline{\lambda}^2-\underline{\lambda}\|H\|)}.
	\end{align*}
	Combining the above estimates gives the desired result.
     \qed
	\end{proof}
	
	\section{Proof of Proposition~\ref{prop: prox_op_ell}}
	\label{pf:prop_prox_op_ell}
	\begin{proof}
		Let $X=U\operatorname{Diag}(\vartheta)U^\top$ and $Y=V\operatorname{Diag}(\zeta)V^\top$, with $U,V$ as in \eqref{prox_center_eigendecom}. Since $(V\otimes U)_{:,1}={1}_{ts}/\sqrt{ts}$, the eigenvalues of $Y\oplus X+J_{ts}$ are $d_{ij}$. Restricting \eqref{eq: def_joint_prox} to such pairs gives
		\[
	 	\min_{\vartheta,\zeta} -\beta\sum_{i=1}^t\sum_{j=1}^s\log d_{ij}+\frac12\|{\vartheta}-\xi\|^2{+\frac12\|\zeta-\eta\|^2} \ {\rm s.t.} \ d_{ij}>0\ \forall\,i,j.
		 \]
		Note that the above minimization problem admits a unique solution, as its extended-valued objective is proper, closed and strongly convex. Its first-order conditions \eqref{eq:joint-prox-eigenvalues} and Lemma~\ref{lemma: gradients}(i) give \mbox{$(X-M,Y-N)+\beta\nabla f(X,Y)=0$}. Hence $(X,Y)$ uniquely solves the strongly convex problem \eqref{eq: def_joint_prox}.
		\qed
		\end{proof}
\end{appendices}


%
%


\end{document}